\documentclass[hidelinks,onefignum,onetabnum]{siamart251216}
\usepackage{amsfonts,amssymb,amsopn,booktabs,graphicx,placeins}
\crefname{algorithm}{Algorithm}{Algorithms}
\Crefname{algorithm}{Algorithm}{Algorithms}
\newcommand{\algstep}[1]{\par\smallskip\noindent\textbf{Step #1.}\enspace}

\newsiamremark{remark}{Remark}
\newsiamremark{example}{Example}
\crefname{example}{Example}{Examples}
\crefname{remark}{Remark}{Remarks}
\newcommand{\R}{\mathbb R}
\newcommand{\T}{^{\mathsf T}}
\newcommand{\norm}[1]{\left\lVert #1\right\rVert}
\newcommand{\ip}[2]{\langle #1,#2\rangle}
\newcommand{\prox}{\operatorname{prox}}
\newcommand{\dist}{\operatorname{dist}}
\newcommand{\dom}{\operatorname{dom}}
\newcommand{\ri}{\operatorname{ri}}
\newcommand{\supp}{\operatorname{supp}}
\newcommand{\sign}{\operatorname{sign}}

\newcommand{\Xs}{\mathcal X}
\newcommand{\ST}{\mathcal S}
\newcommand{\eps}{\varepsilon}
\newcommand{\sd}{\partial_{\mathrm B}}

\newcommand{\K}{\mathcal K}
\newcommand{\Ts}{\mathcal T}
\newcommand{\xh}{\widehat x}
\newcommand{\us}{\bar\xi}
\newcommand{\xs}{\bar x}
\hypersetup{pdftitle={A Semismooth Newton Method for the Proximal Point Equation in Composite Convex Optimization},pdfauthor={Kangkang Deng},pdfsubject={The proximal point equation for composite convex optimization}}
\headers{Semismooth Newton for the Proximal Point Equation}{Kangkang Deng}
\title{A Semismooth Newton Method for the Proximal Point Equation in Composite Convex Optimization}
\author{Kangkang Deng}
\begin{document}
\maketitle
\begin{abstract}
We propose a semismooth Newton method (SSN-PP) for the proximal point equation associated with the convex objective $\Phi(x)=f(Ax)+h(x)$, where $f$ is twice continuously differentiable and $h$ may be nonsmooth. Evaluating the proximal mapping of $\Phi$ generally requires solving a subproblem. From any inner iterate we recover the exact proximal point and a limiting Jacobian at the same perturbed argument. The resulting Newton system is symmetric, and the perturbation gives a computable relative stopping criterion for the inner iteration. Under quadratic growth, the objective values converge globally at a linear rate with a fixed relative tolerance. For least squares with a polyhedral, group lasso, or sparse group lasso penalty, we characterize nonsingularity of the Newton matrices at a solution by a rank condition. Under this condition and suitable assumptions on the Newton steps, we prove finite termination for polyhedral penalties and local quadratic convergence for the group lasso and sparse group lasso. In tests on three classes of lasso problems, SSN-PP generally took less time than the semismooth Newton augmented Lagrangian method.
MATLAB code is available at \url{https://github.com/KKDeng/SSN-PP}.
\end{abstract}
\begin{keywords}
proximal point algorithm, semismooth Newton method, generalized Jacobian, composite convex optimization, regularized least squares
\end{keywords}
\begin{MSCcodes}90C25, 90C53, 65K05\end{MSCcodes}

\setlength{\abovedisplayskip}{8.5pt plus 2pt minus 4pt}
\setlength{\belowdisplayskip}{8.5pt plus 2pt minus 4pt}
\section{Introduction}\label{intro}
We consider the composite convex optimization problem
\begin{equation}\label{model}
 \min_{x\in\R^n}\ \Phi(x):=f(Ax)+h(x),
\end{equation}
where $A\in\R^{m\times n}$, $f:\R^m\to\R$ is convex and twice continuously differentiable, and $h:\R^n\to(-\infty,+\infty]$ is proper, closed, and convex. We assume that the solution set $\Xs$ is nonempty. In statistical estimation, $f$ measures the fit to the data and $h$ imposes structure on the coefficients. For instance, with a least squares loss, the lasso~\cite{Tib96} selects individual variables, the group lasso~\cite{YL06} selects groups of variables, and the sparse group lasso~\cite{SFHT13} allows for sparsity within the selected groups.

Coordinate descent~\cite{FHT10} and accelerated proximal gradient methods~\cite{BT09} are widely used first-order methods for structured instances of \eqref{model}. Second-order methods include proximal Newton methods~\cite{LSS14} and semismooth Newton methods~\cite{GL08}. For the lasso, Xiao et~al.~\cite{XLWZ18} apply a regularized semismooth Newton method to the forward-backward equation
\[
 x=\prox_{\tau h}\big(x-\tau A\T\nabla f(Ax)\big).
\]
Here the proximal mapping acts only on $h$ and reduces to soft thresholding. Deng et~al. applied semismooth Newton methods to primal-dual systems derived from augmented Lagrangians for multiblock composite optimization~\cite{DDHW25} and semidefinite programming~\cite{DHDW26}.

For large-scale lasso problems, Li, Sun, and Toh~\cite{Li18} proposed the semismooth Newton augmented Lagrangian method (SSNAL). They apply the augmented Lagrangian method to the dual and solve each subproblem by a semismooth Newton method. The efficiency of SSNAL on sparse problems stems in part from the second-order sparsity of the inner Newton matrix $I+\sigma A_S A_S\T$, where $\sigma>0$ is the penalty parameter and $S$ is the support of the vector obtained by soft thresholding. Thus, when $|S|\ll n$, few columns of $A$ are needed. Under the assumptions of~\cite{Li18}, the distance of the primal iterates to the solution set converges Q-superlinearly to zero if the penalty parameter tends to infinity. Related methods have been developed for the fused lasso~\cite{LST18F}, clustered lasso~\cite{LLST19}, sparse group lasso~\cite{sgl}, and linear programming~\cite{LST20}.

Our starting point is the proximal point algorithm~\cite{Rock76} applied directly to \eqref{model}. Given $x\in\R^n$ and $\sigma>0$, its exact iteration is
\begin{equation}\label{eqprox}
 x^+=\prox_{\sigma\Phi}(x):=\arg\min_{z\in\R^n}
 \left\{\Phi(z)+\frac{1}{2\sigma}\norm{z-x}^2\right\}.
\end{equation}
An exact augmented Lagrangian step on the dual gives the same update~\cite{RockALM}. If $e_\sigma\Phi(x)$ denotes the minimum value in \eqref{eqprox}, then $\prox_{\sigma\Phi}(x)=x-\sigma\nabla e_\sigma\Phi(x)$~\cite{RW98}. Thus, even when a Newton method is used to compute $\prox_{\sigma\Phi}(x)$, the proximal point iteration is a gradient step on the Moreau envelope.

Our aim is to exploit the second-order information obtained in solving the proximal subproblem to accelerate the proximal point iteration itself. To this end, we use the fact that $x\in\Xs$ if and only if $x=\prox_{\sigma\Phi}(x)$ and apply a semismooth Newton method~\cite{QiSun93} to the proximal point equation
\begin{equation}\label{fp}
 F_\sigma(x):=x-\prox_{\sigma\Phi}(x)=0.
\end{equation}
The identity $F_\sigma=\sigma\nabla e_\sigma\Phi$ relates this approach to Newton methods for minimizing the Moreau envelope. Fukushima and Qi~\cite{FQ96} studied such a method for nonsmooth convex minimization. Lin et~al.~\cite{LMH19} used inexact proximal points in a quasi-Newton method. Related Newton methods apply to subgradient systems~\cite{Gfr25,KMP23} and normal maps~\cite{OM25}.

The main difficulty in applying a semismooth Newton method to \eqref{fp} lies in evaluating the proximal mapping of $\Phi$ and its generalized Jacobian. Even when $\prox_{\sigma h}$ admits a closed-form expression, the evaluation of $\prox_{\sigma\Phi}(x)$ generally requires solving a subproblem. In practice, this subproblem can only be solved approximately. A further difficulty arises from the fact that a small error in the computed proximal point may lead to a large error in the corresponding derivative. It is therefore important to understand how the inexact solution of the proximal subproblem affects the construction of the Newton equation and the convergence of the resulting method.

In this paper, we address these issues and make the following contributions.
\begin{enumerate}
\item[(i)] We propose SSN-PP, an inexact semismooth Newton method for the proximal point equation \eqref{fp} of the full objective $\Phi$. When $\prox_{\sigma h}$ is semismooth, we compute the proximal point by applying an inner semismooth Newton method to an equation in $\R^m$. We characterize the B-subdifferential of $\prox_{\sigma\Phi}$ in terms of $\nabla^2 f$ and the B-subdifferential of $\prox_{\sigma h}$. When the inner iteration stops, we obtain a perturbed argument $\xh$ at which both the computed proximal point and the limiting Jacobian are exact.
\item[(ii)] Under quadratic growth, we establish global linear convergence of the objective values with a fixed relative tolerance for the proximal subproblems and proximal parameters bounded above and away from zero. For least squares with a polyhedral, group lasso, or sparse group lasso penalty, we verify quadratic growth and characterize nonsingularity of the Newton matrices at a solution by a rank condition. With this rank condition and suitable accuracy and acceptance criteria for the Newton steps, we prove finite termination in the polyhedral case and local quadratic convergence for the group models.
\item[(iii)] In our implementations for the lasso, group lasso, and sparse group lasso, both Newton systems use the same active columns of $A$ at a given inner iterate. With a common stopping criterion, SSN-PP generally outperforms SSNAL in computing time.
\end{enumerate}

\paragraph{Notation}
We use $\norm{\cdot}$ for the Euclidean norm and its induced matrix norm. For a locally Lipschitz mapping $P$, $\sd P(u)$ consists of all limits of $P'(u_j)$ along sequences of differentiability points $u_j\to u$. Its convex hull is the Clarke generalized Jacobian $\partial_C P(u)$. We call $P$ semismooth at $u$ if it is directionally differentiable there and $P(u+v)-P(u)-Mv=o(\norm v)$ for $M\in\partial_C P(u+v)$ as $v\to0$. For strong semismoothness we require an $O(\norm v^2)$ remainder. When $\sigma=1$ we write $\prox_h$ and $\prox_\Phi$. For an index set $S$, $x_S$ consists of the components of $x$ indexed by $S$, and $A_S$ is the corresponding submatrix of $A$. We denote the gradient and Hessian of $f\circ A$ by
\[
 G(z)=A\T\nabla f(Az),\qquad B(z)=A\T\nabla^2 f(Az)A .
\]

\section{A semismooth Newton method for the proximal point equation}\label{sec:method}
We first consider the exact SSN-PP iteration for \eqref{fp} with fixed $\sigma>0$. For now we assume that $\prox_{\sigma\Phi}$ is semismooth and the matrices $I-V_k$ are nonsingular.

\begin{algorithm}[!ht]
\caption{The exact SSN-PP method for \eqref{fp}}\label{exact}
\noindent Choose $x_0\in\R^n$. For $k=0,1,\ldots$, perform the following steps.
\algstep{1}Compute $F_\sigma(x_k)$. If $F_\sigma(x_k)=0$, stop.
\algstep{2}Choose $V_k\in\sd\prox_{\sigma\Phi}(x_k)$ and solve
\begin{equation}\label{newt}
 (I-V_k)d_k=-F_\sigma(x_k).
\end{equation}
\algstep{3}Set $x_{k+1}=x_k+d_k$.
\end{algorithm}

The proximal point algorithm takes $-F_\sigma(x_k)$ as its step. Algorithm~\ref{exact} uses the same vector as the right-hand side of \eqref{newt} and also requires a limiting Jacobian of $\prox_{\sigma\Phi}$. We show how to obtain both quantities from an exact or approximate solution of a single equation in $\R^m$. In what follows we suppress the index $k$.

\subsection{Computing the proximal point}\label{sec:point}
The optimality condition for \eqref{eqprox} gives
\begin{equation}\label{proxopt}
 z=\prox_{\sigma\Phi}(x)\quad\Longleftrightarrow\quad
 z=\prox_{\sigma h}\big(x-\sigma A\T\nabla f(Az)\big).
\end{equation}
The forward-backward step uses $\nabla f(Ax)$. In \eqref{proxopt} the gradient depends on the unknown $z$. For $y\in\R^m$, set
\begin{equation}\label{uy}
 u=x+\sigma A\T y,\qquad z=\prox_{\sigma h}(u),\qquad
 R(y)=y+\nabla f(Az).
\end{equation}
The equation $R(y)=0$ has a unique solution. Indeed, at any zero we have $u=x-\sigma G(z)$, so \eqref{proxopt} gives $z=\prox_{\sigma\Phi}(x)$. Conversely, this proximal point determines the zero $y=-\nabla f(Az)$. For the least squares loss this convention gives $y=b-Az$.

For $Q\in\sd\prox_{\sigma h}(u)$ and $C=\nabla^2 f(Az)$, consider the matrix
\begin{equation}\label{W}
 W=I+\sigma C AQA\T .
\end{equation}
Every such $Q$ is symmetric and satisfies $0\preceq Q\preceq I$, since $\prox_{\sigma h}$ is nonexpansive and is the gradient of a convex function~\cite{RW98}. Thus $W$ is nonsingular, as
\[
 \det W=\det(I+\sigma C^{1/2}AQA\T C^{1/2})\ge1 .
\]
When $\prox_{\sigma h}$ is semismooth at $u$, the expansion of $\nabla f$ gives
\[
 R(y+v)-R(y)=W_v v+o(\norm v),
\]
where $W_v$ is formed by \eqref{W} at $y+v$. We therefore use $W\Delta y=-R(y)$ as the inner Newton equation. In section~\ref{sec:dual} we give a globally convergent inner method for least squares. For the outer iteration we will use $A\T R(y)$ to control the error.

\subsection{The generalized Jacobian of the proximal mapping}\label{sec:jac}
For a zero of $R$, the relation $x=u+\sigma G(z)$ expresses the center $x$ of the proximal subproblem in terms of $u$. This change of variables allows us to recover the entire B-subdifferential.

\begin{theorem}\label{transfer}
For $\sigma>0$ the mapping
\[
 T_\sigma(u)=u+\sigma G(\prox_{\sigma h}(u))
\]
is a bijection of $\R^n$ onto itself. Both $T_\sigma$ and its inverse are locally Lipschitz continuous, and
\begin{equation}\label{inverse}
 T_\sigma^{-1}(x)=x-\sigma G(\prox_{\sigma\Phi}(x)),\qquad
 \prox_{\sigma\Phi}(T_\sigma(u))=\prox_{\sigma h}(u).
\end{equation}
For $x=T_\sigma(u)$ and $z=\prox_{\sigma h}(u)$, we have
\begin{equation}\label{jac}
 \sd\prox_{\sigma\Phi}(x)
 =\left\{Q(I+\sigma B(z)Q)^{-1}: Q\in\sd\prox_{\sigma h}(u)\right\}.
\end{equation}
\end{theorem}
\begin{proof}
The identities in \eqref{inverse} and bijectivity follow from \eqref{proxopt}. Both proximal mappings are nonexpansive and $G$ is continuously differentiable, which proves the local Lipschitz assertions.

Suppose that $\prox_{\sigma h}$ is differentiable at $u$ with derivative $Q$. Then $T_\sigma'(u)=I+\sigma B(z)Q$. The local Lipschitz bound for $T_\sigma^{-1}$ gives a positive lower bound for $\norm{T_\sigma'(u)v}$ on the unit sphere. Inverting the first-order expansion of $T_\sigma$ at $u$ gives differentiability of $T_\sigma^{-1}$ at $x$. By \eqref{inverse},
\[
 (\prox_{\sigma\Phi})'(x)=Q(I+\sigma B(z)Q)^{-1}.
\]
Conversely, differentiability of $\prox_{\sigma\Phi}$ at $x$ implies that of $T_\sigma^{-1}$ at $x$ and, by the same argument, that of $T_\sigma$ and $\prox_{\sigma h}$ at $u$. Along corresponding sequences of differentiability points, the matrices $Q$ are bounded and $B$ is continuous. Since $I+\sigma B(z)Q$ is nonsingular for every $0\preceq Q\preceq I$ by the determinant identity used in \eqref{W}, passing to limits in both directions proves \eqref{jac}.
\end{proof}

The same change of variables preserves semismoothness. For a quadratic loss, the second remainder in \eqref{remainder} vanishes. We use this fact in the proof of finite termination.

\begin{proposition}\label{ssprod}
If $\prox_{\sigma h}$ is semismooth at $u'$, then $\prox_{\sigma\Phi}$ is semismooth at $x'=T_\sigma(u')$. If $\prox_{\sigma h}$ is strongly semismooth at $u'$ and $B$ is locally Lipschitz at $z'=\prox_{\sigma h}(u')$, then $\prox_{\sigma\Phi}$ is strongly semismooth at $x'$.
\end{proposition}
\begin{proof}
For a direction $a$, the quotients $(T_\sigma^{-1}(x'+ta)-u')/t$ are bounded as $t\downarrow0$. Since $T_\sigma$ is locally Lipschitz and directionally differentiable at $u'$, each limit point $v$ satisfies $T_\sigma'(u';v)=a$. The local lower Lipschitz bound for $T_\sigma$ carries over to $T_\sigma'(u';\cdot)$, so $v$ is unique. This proves directional differentiability of $T_\sigma^{-1}$ at $x'$ and hence of $\prox_{\sigma\Phi}$.

Let $x,u,z$ be as in Theorem~\ref{transfer}, let $V$ correspond to $Q$ in \eqref{jac}, and write $\Delta x=x-x'$ and similarly for $u$ and $z$. Using $(I-\sigma VB(z))Q=V$, we obtain
\begin{equation}\label{remainder}
\begin{aligned}
 \Delta z-V\Delta x
 &=(I-\sigma VB(z))(\Delta z-Q\Delta u)\\
 &\quad-\sigma V\big(G(z)-G(z')-B(z)\Delta z\big).
\end{aligned}
\end{equation}
Both $\Delta z$ and $\Delta u$ are $O(\norm{\Delta x})$. The two remainders on the right are $o(\norm{\Delta x})$ by semismoothness and continuous differentiability, respectively. Under the stronger assumptions both are $O(\norm{\Delta x}^2)$. The estimates extend to the convex hull of the matrices $V$, proving the result.
\end{proof}

By the matrix inversion formula, each matrix in \eqref{jac} admits the representation
\begin{equation}\label{V}
 V=Q-\sigma QA\T W^{-1}CAQ ,
\end{equation}
where $W$ is precisely the inner Newton matrix in \eqref{W}. A product with $V$ therefore requires just one solve with $W$. We can also solve the outer equation directly by a symmetric reduction.

\begin{proposition}\label{reduce}
Under the notation of Theorem~\ref{transfer}, let $V$ correspond to $Q$ in \eqref{jac} and set
\begin{equation}\label{H}
 D=Q^{1/2},\qquad H=I-Q+\sigma DB(z)D .
\end{equation}
Then $I-V$ and $H$ are positive semidefinite and
\begin{equation}\label{kernel}
 \ker(I-V)=\ker H=\ker B(z)\cap\ker(I-Q).
\end{equation}
If $H$ is nonsingular, the Newton direction in \eqref{newt} is given by
\begin{equation}\label{exactsolve}
 Hs=-D F_\sigma(x),\qquad d=Ds-F_\sigma(x).
\end{equation}
\end{proposition}
\begin{proof}
Write $B=B(z)$. By \eqref{jac},
\[
 0\preceq V=D(I+\sigma DBD)^{-1}D\preceq Q\preceq I .
\]
If $Va=a$, then $Qa=Da=a$ and $a$ belongs to the unit eigenspace of $(I+\sigma DBD)^{-1}$. Hence $\ip a{Ba}=0$, so $Ba=0$. Conversely, $Qa=a$ and $Ba=0$ imply $Va=a$. The identity $\ip a{Ha}=\ip a{(I-Q)a}+\sigma\ip{Da}{BDa}$ gives the same kernel for $H$. If $H$ is nonsingular, direct multiplication gives
\begin{equation}\label{inverseH}
 (I-V)^{-1}=I+DH^{-1}D ,
\end{equation}
which proves \eqref{exactsolve}.
\end{proof}

As an illustration with a nonconstant Hessian, let $h(x)=\lambda\norm{x}_1$, $\lambda>0$, and take the logistic loss
\[
 f(t)=\sum_{i=1}^m\log(1+\exp(-b_i t_i)),\qquad b_i\in\{-1,1\}.
\]
Then $C=\nabla^2 f(Az)$ is diagonal with entries $e^{b_i(Az)_i}/(1+e^{b_i(Az)_i})^2$. For $S=\supp z$, choose $Q$ to be the coordinate projector onto $S$, taking the zero derivative at the soft thresholds. Equations \eqref{W} and \eqref{H} give
\[
 W=I+\sigma C A_S A_S\T,\qquad H_S=\sigma A_S\T C A_S .
\]
Here $H_S$ is the principal submatrix on $S$. The two systems use the same columns of $A$ even as the row weights vary with $z$.

\begin{remark}\label{normal}
The normal map~\cite{OM25} associated with $\prox_{\sigma h}$ and $\sigma G$ is $u\mapsto T_\sigma(u)-\prox_{\sigma h}(u)$. Its value at $u$ is $x-z$. Since
\[
 (I-V)(I+\sigma B(z)Q)=I-Q+\sigma B(z)Q ,
\]
solving $(I-Q+\sigma B(z)Q)a=z-x$ gives the same direction $d=z-x+Qa$. The system in \eqref{exactsolve} is symmetric even when $B(z)$ and $Q$ do not commute.
\end{remark}

\subsection{Inexact solution of the proximal subproblem}\label{sec:inexact}
When the inner iteration stops with $R(y)\ne0$, the computed $z$ need not equal $\prox_{\sigma\Phi}(x)$. We identify the point at which $z$ and the Jacobian formula \eqref{jac} are both exact.

\begin{proposition}\label{shift}
For any $y\in\R^m$, let $u,z,R(y)$ be given by \eqref{uy} and set
\begin{equation}\label{center}
 \xh=x+\sigma A\T R(y).
\end{equation}
For every $Q\in\sd\prox_{\sigma h}(u)$ and $V=Q(I+\sigma B(z)Q)^{-1}$, we have
\begin{equation}\label{pair}
 z=\prox_{\sigma\Phi}(\xh),\qquad V\in\sd\prox_{\sigma\Phi}(\xh).
\end{equation}
\end{proposition}
\begin{proof}
We have $T_\sigma(u)=u+\sigma G(z)=x+\sigma A\T R(y)=\xh$. The result follows from Theorem~\ref{transfer}.
\end{proof}

\paragraph{A relative error criterion}
The perturbation $\xh-x$ measures the error in the inner solve. By \eqref{pair}, the residual of the outer equation at $\xh$ is $r:=F_\sigma(\xh)=\xh-z$. For fixed $\theta\in(0,1)$ we require
\begin{equation}\label{stop}
 \norm{\xh-x}=\sigma\norm{A\T R(y)}\le\theta\norm{\xh-z}.
\end{equation}
For related relative error criteria, see~\cite{Sol99}. By nonexpansiveness of $\prox_{\sigma\Phi}$ and $F_\sigma$,
\begin{equation}\label{equiv}
 \norm{z-\prox_{\sigma\Phi}(x)}\le\theta\norm{\xh-z},\quad
 (1-\theta)\norm{\xh-z}\le\norm{F_\sigma(x)}\le(1+\theta)\norm{\xh-z}.
\end{equation}
If $x\notin\Xs$, any inner sequence with $R(y_j)\to0$ satisfies \eqref{stop} after finitely many iterations. Indeed, $\xh_j\to x$ and $\xh_j-z_j=F_\sigma(\xh_j)\to F_\sigma(x)\ne0$.

Such a sequence can also be obtained from primal approximations $a_j\to\prox_{\sigma\Phi}(x)$ by taking $y_j=-\nabla f(Aa_j)$ in \eqref{uy}. To see that the subproblem admits a convergent iteration even without a global Lipschitz bound on $G$, consider the proximal gradient step
\[
 a_{j+1}=\prox_{\tau h}\big(a_j-\tau(G(a_j)+(a_j-x)/\sigma)\big).
\]
Set $a_0=\prox_{\sigma h}(x)$ and $a_*=\prox_{\sigma\Phi}(x)$. The proximal subproblem has modulus of strong convexity $1/\sigma$ and admits $G(a_0)$ as a subgradient at $a_0$. Hence $\norm{a_0-a_*}\le\sigma\norm{G(a_0)}$. Take $L$ to bound $\norm{B(a)+I/\sigma}$ on the closed ball about $a_0$ of radius $2\sigma\norm{G(a_0)}$. For $0<\tau\le1/L$ the mean value formula and nonexpansiveness give $\norm{a_{j+1}-a_*}\le(1-\tau/\sigma)\norm{a_j-a_*}$ as long as $a_j$ is in the ball. The triangle inequality keeps all the iterates there. For the least squares problems considered below, we use the dual Newton method of section~\ref{sec:dual}.

\paragraph{Effect on the Newton equation}
Even when \eqref{stop} holds with a small $\theta$, the computed derivative can be far from $\sd\prox_{\sigma\Phi}(x)$. In the scalar example of section~\ref{intro}, take $x=1-\eps$ and $y=3\eps/2$. Then $u=1+\eps/2$, $z=\eps/2$, and $\xh=1+\eps$. Thus
\[
 \frac{\norm{\xh-x}}{\norm{\xh-z}}=\frac{2\eps}{1+\eps/2}\to0,
 \qquad (\prox_\Phi)'(x)=0,\qquad V=(\prox_\Phi)'(\xh)=1/2 .
\]
We therefore linearize $F_\sigma$ at $\xh$. Choosing $Q$ at the final $u$ in \eqref{uy} gives $I-V\in\sd F_\sigma(\xh)$ by Proposition~\ref{shift}. The Newton equation is $(I-V)d=-F_\sigma(\xh)$. By Proposition~\ref{reduce}, if $I-V$ is nonsingular, we can compute $d$ without forming $V$ by solving
\begin{equation}\label{solve}
 Hs=-Dr,\qquad d=Ds-r .
\end{equation}
Since $\xh-r=z$, the trial point $w=\xh+d=z+Ds$ is a correction to the computed proximal point. For any approximate solution $s$ and $d=Ds-r$, \eqref{jac} and \eqref{H} give
\begin{equation}\label{residual}
 (I-V)d+r=D(I+\sigma DB(z)D)^{-1}(Hs+Dr).
\end{equation}
Since $0\preceq D\preceq I$, the norm of the Newton residual is at most $\norm{Hs+Dr}$. Thus the accuracy of this linear solve can be controlled independently of the tolerance $\theta$ in \eqref{stop}.

\paragraph{Acceptance of the Newton step}
The decrease is measured from the current iterate $x$. Since $r/\sigma\in\partial\Phi(z)$ and $x-z=r-(\xh-x)$, convexity and \eqref{stop} give
\begin{equation}\label{descent}
 \Phi(x)-\Phi(z)\ge\frac1\sigma\ip{r}{x-z}
 \ge \frac{1-\theta}{\sigma}\norm r^2 .
\end{equation}
For $\beta\in(0,1-\theta)$, we accept a trial point $v$ if
\begin{equation}\label{accept}
 \Phi(v)\le\Phi(z)+\frac{\beta}{\sigma}\norm r^2 .
\end{equation}
If $I-V$ is singular or the solve is skipped or fails, we take $z$ as the next iterate. Otherwise we test $w$. If $w$ fails \eqref{accept}, we may also test the proximal gradient step
\begin{equation}\label{pg}
 q=\prox_{\tau h}(w-\tau G(w)), \qquad \tau>0 .
\end{equation}
In the least squares applications we make this additional test for the group models and omit it for the lasso. Example~\ref{ex:reject} explains its role. The update is
\begin{equation}\label{update}
 x_{k+1}=
 \begin{cases}
 w_k & \text{if $w_k$ is computed and satisfies \eqref{accept},}\\
 q_k & \text{if $q_k$ is computed and satisfies \eqref{accept},}\\
 z_k & \text{otherwise.}
 \end{cases}
\end{equation}

\begin{algorithm}[!ht]
\caption{The inexact SSN-PP method for \eqref{fp}}\label{alg}
\noindent Choose $x_0\in\dom h$, $0<\theta<1$, and $0<\beta<1-\theta$. For $k=0,1,\ldots$, perform the following steps.
\algstep{1}If $0\in\partial\Phi(x_k)$, stop. Choose $\sigma_k\in[\underline\sigma,\overline\sigma]$. Find $\xh_k$ and $z_k$ such that
\[
 z_k=\prox_{\sigma_k\Phi}(\xh_k),\qquad
 \norm{\xh_k-x_k}\le\theta\norm{\xh_k-z_k}.
\]
\algstep{2}Choose $V_k\in\sd\prox_{\sigma_k\Phi}(\xh_k)$ by Proposition~\ref{shift}. If $I-V_k$ is nonsingular and a Newton step is attempted, solve approximately
\[
 (I-V_k)d_k=-F_{\sigma_k}(\xh_k).
\]
\algstep{3}If $d_k$ is available, set $w_k=\xh_k+d_k$ and use \eqref{update}. Otherwise, set $x_{k+1}=z_k$.
\end{algorithm}

Here $0<\underline\sigma\le\overline\sigma<\infty$ and $\tau>0$ in \eqref{pg} are fixed. In Step~1 we use \eqref{uy} and \eqref{center} with any $y_k$ satisfying \eqref{stop}. Proposition~\ref{shift} then gives $z_k=\prox_{\sigma_k\Phi}(\xh_k)$ without a second proximal solve. Step~2 is the Newton equation of Algorithm~\ref{exact} at $\xh_k$. We solve it using \eqref{solve} with $r_k=F_{\sigma_k}(\xh_k)=\xh_k-z_k$. Thus $d_k$ is measured from $\xh_k$, and the trial point is $w_k=z_k+D_ks_k$.

\newpage
\subsection{Global convergence under quadratic growth}\label{sec:global}
The estimate below allows the Newton step to be skipped at any iteration.

\begin{theorem}\label{global}
Let $\{x_k\}$ be generated by Algorithm~\ref{alg} and let $\xs\in\Xs$. Suppose that for some $c>0$,
\begin{equation}\label{qg}
 \dist(x,\Xs)^2\le c\big(\Phi(x)-\Phi(\xs)\big)
 \qquad\text{whenever }\Phi(x)\le\Phi(x_0).
\end{equation}
Then
\begin{equation}\label{contract}
 \Phi(x_{k+1})-\Phi(\xs)\le
 \frac{c+\beta\sigma_k}{c+(1-\theta)\sigma_k}\big(\Phi(x_k)-\Phi(\xs)\big).
\end{equation}
In particular, $\{\Phi(x_k)\}$ converges Q-linearly to the optimal value and $\{\dist(x_k,\Xs)\}$ converges R-linearly to zero.
\end{theorem}
\begin{proof}
Write $x=x_k$, $x^+=x_{k+1}$, $\sigma=\sigma_k$, and $r=\xh-z$. By \eqref{descent} and \eqref{accept},
\begin{equation}\label{down}
 \Phi(x)-\Phi(x^+)\ge\frac{1-\theta-\beta}{\sigma}\norm r^2,\qquad
 \Phi(x^+)\le\Phi(z)+\frac{\beta}{\sigma}\norm r^2 .
\end{equation}
Both $x^+$ and $z$ belong to the initial level set. By $r/\sigma\in\partial\Phi(z)$ and \eqref{qg},
\[
 \frac1c\dist(z,\Xs)^2\le\Phi(z)-\Phi(\xs)
 \le\frac{\norm r}{\sigma}\dist(z,\Xs)
\]
and consequently
\begin{equation}\label{boundz}
 \dist(z,\Xs)\le\frac{c}{\sigma}\norm r,\qquad
 \Phi(x^+)-\Phi(\xs)\le\frac{c+\beta\sigma}{\sigma^2}\norm r^2.
\end{equation}
Combining the second inequality in \eqref{boundz} with the first one in \eqref{down} yields \eqref{contract}. The rate estimates follow from \eqref{qg} and $\inf_k\sigma_k>0$.
\end{proof}

\section{Regularized least squares}\label{sec:conv}
We now specialize \eqref{model} to
\begin{equation}\label{ls}
 f(t)=\tfrac12\norm{t-b}^2,\qquad
 \Phi(x)=\tfrac12\norm{Ax-b}^2+h(x).
\end{equation}
Thus $G(z)=A\T(Az-b)$ and $B(z)=A\T A$. We consider convex polyhedral $h$, including the weighted lasso $h(x)=\sum_i\lambda_i|x_i|$ with $\lambda_i>0$. For a partition $\mathcal G$ of the variables we also consider
\begin{equation}\label{group}
 h(x)=\lambda\norm{x}_1+\sum_{g\in\mathcal G}\mu_g\norm{x_g},
 \qquad \lambda\ge0,\quad\mu_g>0 .
\end{equation}
The cases $\lambda=0$ and $\lambda>0$ in \eqref{group} give the group lasso and sparse group lasso, respectively. We derive a dual formulation of the inner equation \eqref{uy}, verify \eqref{qg}, and give a rank condition for local convergence of the Newton iteration.

\subsection{The dual of the proximal subproblem}\label{sec:dual}
For \eqref{ls}, $R$ in \eqref{uy} is the gradient of a strongly convex function. Substituting
$f(Az)=\max_y\{\ip{b-Az}y-\tfrac12\norm y^2\}$ into \eqref{eqprox} and minimizing over $z$ gives the dual problem, up to an additive constant,
\begin{equation}\label{dual}
 \min_{y\in\R^m}\ \psi(y):=\tfrac12\norm{y-b}^2+
 \frac1\sigma\max_{z\in\R^n}
 \left\{\ip{x+\sigma A\T y}z-\tfrac12\norm z^2-\sigma h(z)\right\}.
\end{equation}
The maximizer is unique. The function $\psi$ is strongly convex with modulus one and continuously differentiable. For each $y\in\R^m$, we have
\begin{equation}\label{grad}
 u=x+\sigma A\T y,\qquad z=\prox_{\sigma h}(u),\qquad \nabla\psi(y)=y-b+Az .
\end{equation}
In particular, $R(y)=\nabla\psi(y)$ and $\xh=x+\sigma A\T\nabla\psi(y)$. The matrix $W$ in \eqref{W} reduces to $I+\sigma AQA\T$, which is symmetric positive definite. The inner Newton direction $\Delta y$ is therefore a descent direction whenever $\nabla\psi(y)\ne0$.

Following~\cite{Li18,sgl}, we choose the largest $\alpha\in\{1,\delta,\delta^2,\ldots\}$ satisfying
\begin{equation}\label{armijo}
 \psi(y+\alpha\Delta y)\le\psi(y)+\nu\alpha\ip{\nabla\psi(y)}{\Delta y},
 \quad 0<\delta<1,\quad 0<\nu<1/2.
\end{equation}
For the three lasso models $\ip{u-z}z=\sigma h(z)$ by positive homogeneity, so the maximum in \eqref{dual} is simply $\norm z^2/2$.

\begin{algorithm}[!ht]
\caption{An inner semismooth Newton method for \eqref{ls}}\label{inneralg}
\noindent Given $x\notin\Xs$, $\sigma>0$, and $0<\theta<1$, choose $y_0\in\R^m$. For $j=0,1,\ldots$, perform the following steps.
\algstep{1}Compute $u_j,z_j,\nabla\psi(y_j)$ by \eqref{grad} and set $\xh_j=x+\sigma A\T\nabla\psi(y_j)$. If \eqref{stop} holds, return $y_j,u_j,z_j,\xh_j$.
\algstep{2}Choose $Q_j\in\sd\prox_{\sigma h}(u_j)$ and solve
\begin{equation}\label{inner}
 (I+\sigma AQ_jA\T)\Delta y_j=-\nabla\psi(y_j).
\end{equation}
\algstep{3}Choose $\alpha_j$ by \eqref{armijo} and set $y_{j+1}=y_j+\alpha_j\Delta y_j$.
\end{algorithm}

To see that Algorithm~\ref{inneralg} terminates for $x\notin\Xs$, consider the sequence obtained without the relative stopping test. The gradient of $\psi$ is Lipschitz continuous with constant $L=1+\sigma\norm A^2$. By \eqref{inner},
\[
 -\ip{\nabla\psi(y_j)}{\Delta y_j}\ge\max\{\norm{\Delta y_j}^2,L^{-1}\norm{\nabla\psi(y_j)}^2\}.
\]
Thus every $0<\alpha\le 2(1-\nu)/L$ satisfies \eqref{armijo}. The step lengths are bounded away from zero, and summing the decrease in $\psi$ gives $\nabla\psi(y_j)\to0$. This implies finite termination by \eqref{center}--\eqref{stop}. The matrix $Q$ used in the outer step is evaluated at the returned $u_j$, which can differ from the argument used in the last solve of \eqref{inner}.

\subsection{Quadratic growth and nonsingularity of the Newton system}\label{sec:geometry}
Let $\xs\in\Xs$ and $\us=-G(\xs)$. The strict convexity of the least squares loss in $Ax$ implies that $A\xs$, and hence $\us$, is independent of the choice of $\xs$. Define
\begin{equation}\label{K}
 \K=(\partial h)^{-1}(\us),\qquad \Ts=\operatorname{span}(\K-\xs).
\end{equation}
Equivalently, $\K$ is the solution set of $\min_x\{h(x)-\ip{\us}x\}$. In fact,
\begin{equation}\label{gap}
 \Phi(x)-\Phi(\xs)=\tfrac12\norm{A(x-\xs)}^2+
 h(x)-h(\xs)-\ip{\us}{x-\xs} .
\end{equation}
Since both terms on the right-hand side are nonnegative, $\Xs=\{x\in\K:Ax=A\xs\}$. We use this representation to derive an error bound, as in~\cite{zhou}.

\begin{lemma}\label{geometry}
Suppose that $h$ is polyhedral or is given by \eqref{group}. Then $\K$ is a polyhedral set and, for any $\gamma>\Phi(\xs)$, there exists $c>0$ such that
\begin{equation}\label{growth}
 \dist(x,\Xs)^2\le c(\Phi(x)-\Phi(\xs))
 \quad\text{for all } x \text{ with } \Phi(x)\le\gamma .
\end{equation}
Furthermore, for any $\sigma>0$,
\begin{equation}\label{unit}
 \ker(I-Q)\subseteq\Ts \quad\text{for all }
 Q\in\sd\prox_{\sigma h}(\xs+\sigma\us),
\end{equation}
and equality holds for at least one such $Q$.
\end{lemma}
\begin{proof}
In view of \eqref{gap} and Hoffman's error bound \cite{Hoff52} applied to the linear system defining $\Xs$, it suffices for \eqref{growth} to show that $\K$ is polyhedral and
\begin{equation}\label{growthp}
 \dist(x,\K)^2\le c_0\big(h(x)-h(\xs)-\ip{\us}{x-\xs}\big),\qquad \Phi(x)\le\gamma ,
\end{equation}
for some $c_0>0$. Indeed, $\dist(x,\Xs)$ is then bounded by a constant times $\dist(x,\K)+\norm{A(x-\xs)}$.

\emph{Case 1.} Suppose that $h$ is polyhedral. On its polyhedral domain, $h$ is the maximum of finitely many affine functions. Thus $\K$ is defined by requiring each of these functions to be no larger than $h(\xs)+\ip{\us}{x-\xs}$. Hoffman's error bound gives
\[
 \dist(x,\K)\le c_1\big(h(x)-h(\xs)-\ip{\us}{x-\xs}\big)
 \qquad(x\in\dom h).
\]
The term in parentheses is bounded above by $\gamma-\Phi(\xs)$ on the level set. Hence \eqref{growthp} holds without any boundedness assumption on this set.

For the proof of \eqref{unit}, let $K$ be the projection onto $\R^n$ of a face of the epigraph of $h$ contained in its graph. There are finitely many such sets. On $\ri K$ the subdifferential of $h$ is constant, say $D_K$. With $T_K=\operatorname{span}(K-K)$, we have
\begin{equation}\label{face}
 D_K\subseteq\partial h(x)\quad(x\in K),\qquad
 \operatorname{span}(D_K-D_K)=T_K^\perp .
\end{equation}
To verify this, recall that the subdifferential at any point in $\ri K$ is the sum of the convex hull of the gradients of the active affine functions and the cone generated by the active constraint normals of the domain \cite{RW98}. All these indices remain active on $K$. Differences of the active gradients, together with the active normals, span $T_K^\perp$.

By \eqref{face}, the polyhedra $K+\sigma D_K$ have nonempty interiors. They cover $\R^n$ since $x=\prox_{\sigma h}(u)$ if and only if $u-x\in\sigma\partial h(x)$. On $K+\sigma D_K$ the proximal mapping is affine with linear part equal to the orthogonal projector onto $T_K$. Indeed, $\prox_{\sigma h}(x+\sigma \xi)=x$ for $x\in K$, $\xi\in D_K$, and the variations in $x$ and $\xi$ are orthogonal. Consequently the elements of the B-subdifferential at $u$ are precisely the projectors corresponding to the polyhedra containing $u$.

If $\xs+\sigma\us\in K+\sigma D_K$, then $\xs\in K$ and $\us\in D_K$. Hence $K\subseteq\K$, which proves \eqref{unit}. Conversely, the face of the epigraph exposed by $(\us,-1)$ projects onto $\K$ itself. The corresponding projector has range $\Ts$.

\emph{Case 2.} Suppose that $h$ is given by \eqref{group}. Denote by $\ST_\lambda$ the soft thresholding operator, i.e., $(\ST_\lambda(x))_i=\sign(x_i)(|x_i|-\lambda)_+$. For each $g\in\mathcal G$, let
\begin{equation}\label{directions}
 v_g=\mu_g^{-1}\ST_\lambda(\us_g),\qquad
 \mathcal E=\{g\in\mathcal G:\norm{v_g}=1\}.
\end{equation}
Since $\us\in\partial h(\xs)$ and $h$ is positively homogeneous, we have $h(\xs)=\ip{\us}{\xs}$ and $\us\in\partial h(0)$. The latter inclusion is equivalent to $\norm{v_g}\le1$ for every $g$, since $\us_g-\ST_\lambda(\us_g)$ is the projection of $\us_g$ onto $[-\lambda,\lambda]^{|g|}$. In particular,
\begin{equation}\label{groupbound}
 \lambda\norm{x_g}_1+\mu_g\norm{x_g}-\ip{\us_g}{x_g}
 \ge \mu_g\big(\norm{x_g}-\ip{v_g}{x_g}\big)\ge0 .
\end{equation}
For $g\notin\mathcal E$ the middle term is bounded below by $\mu_g(1-\norm{v_g})\norm{x_g}$. For $g\in\mathcal E$ it vanishes precisely on the ray $\R_+v_g$, on which the first inequality is an equality by the definition of $\ST_\lambda$. It follows that
\begin{equation}\label{rays}
 \K=\{x:x_g\in\R_+v_g\ (g\in\mathcal E),\quad x_g=0\ (g\notin\mathcal E)\}.
\end{equation}
In particular, $\K$ is polyhedral. As $\mu_g>0$ for every $g$, the level set in \eqref{growthp} is bounded. For $g\in\mathcal E$,
\[
 \dist(x_g,\R_+v_g)^2\le
 \norm{x_g-\norm{x_g}v_g}^2
 =2\norm{x_g}\big(\norm{x_g}-\ip{v_g}{x_g}\big).
\]
Combining this estimate with \eqref{groupbound} and the boundedness of the level set gives \eqref{growthp}.

It remains to prove \eqref{unit}. Recall from \cite{sgl} that, for $z=\prox_{\sigma h}(u)$,
\begin{equation}\label{shrink}
 z_g=\left(1-\frac{\sigma\mu_g}{\norm{\ST_{\sigma\lambda}(u_g)}}\right)_+
 \ST_{\sigma\lambda}(u_g),
\end{equation}
where the right-hand side is defined to be zero when $\ST_{\sigma\lambda}(u_g)=0$. At a point of differentiability with $z_g\ne0$, the nonzero part of the corresponding block of the Jacobian is
\begin{equation}\label{Qg}
 Q_g=\frac{z_gz_g\T}{\norm{z_g}^2}
 +\frac{\norm{z_g}}{\norm{z_g}+\sigma\mu_g}
 \left(I-\frac{z_gz_g\T}{\norm{z_g}^2}\right).
\end{equation}
In this formula the coordinates for which $|(u_g)_i|\le\sigma\lambda$ are omitted if $\lambda>0$. If $\lambda=0$ all coordinates of the group are included.

At $u=\xs+\sigma\us$ we have $\ST_{\sigma\lambda}(u_g)=\xs_g+\sigma\mu_gv_g$ by \eqref{rays} and the definition of $v_g$. If $\xs_g\ne0$, then $\ker(I-Q_g)=\operatorname{span}\{v_g\}$ by \eqref{Qg}. If $\xs_g=0$ and $g\in\mathcal E$, the two possible limiting matrices are $0$ and $v_gv_g\T$. For $g\notin\mathcal E$ the corresponding block vanishes in a neighborhood of $u_g$. A coordinate at the threshold $\sigma\lambda$ has zero component in $v_g$ and hence does not affect this null space. Thus \eqref{unit} follows from \eqref{rays}. Finally, the limits $v_gv_g\T$ for all zero groups in $\mathcal E$ can be attained simultaneously by considering $u_g+t v_g$ as $t\downarrow0$, with additional perturbations of order $o(t)$ if necessary to ensure differentiability. This proves the last assertion of the lemma.
\end{proof}

Nonsingularity depends on the subspace $\Ts$ parallel to the affine hull of $\K$. This subspace may strictly contain the tangent cone to $\K$ at $\xs$.

\begin{theorem}\label{rank}
Under the assumptions of Lemma~\ref{geometry}, the following statements are equivalent for any $\sigma>0$.
\begin{enumerate}
\item[(i)] $\ker A\cap\Ts=\{0\}$.
\item[(ii)] Every element of $\sd F_\sigma(\xs)$ is positive definite.
\item[(iii)] Every element of $\partial_C F_\sigma(\xs)$ is nonsingular.
\end{enumerate}
If any of these conditions holds, $\xs$ is the unique minimizer of $\Phi$ in \eqref{ls}.
\end{theorem}
\begin{proof}
Since $T_\sigma^{-1}(\xs)=\xs+\sigma\us$, the equivalence of (i) and (ii) follows from \eqref{jac}, \eqref{kernel}, and Lemma~\ref{geometry}. All elements of $\sd F_\sigma(\xs)$ are positive semidefinite. Taking their convex hull proves the equivalence of (ii) and (iii). The difference of any two solutions belongs to $\ker A\cap\Ts$ by \eqref{gap}, which proves uniqueness.
\end{proof}

For the weighted lasso with $\lambda_i>0$, define the equicorrelation set \cite{Tib13,DV23} by $\mathcal E_1=\{i:|\us_i|=\lambda_i\}$. In this case $\K$ is given by $x_{\mathcal E_1^c}=0$ and $\us_i x_i\ge0$ for $i\in\mathcal E_1$. For \eqref{group} we have the representation \eqref{rays}. In either case, condition~{\rm(i)} in Theorem~\ref{rank} is equivalent to full column rank of the corresponding matrix in \eqref{rankmat}.
\begin{equation}\label{rankmat}
 \begin{array}{ll}
 A_{\mathcal E_1} & \text{for the weighted lasso},\\[2pt]
 [A_gv_g]_{g\in\mathcal E} & \text{for the group lasso and sparse group lasso}
 \end{array}
\end{equation}
In both cases the index set includes indices at which the solution is zero and the corresponding dual constraint is active. For the group models the number of columns in \eqref{rankmat} may be much smaller than the number of nonzero components of $\xs$. For the unweighted group lasso the same rank condition characterizes tilt stability~\cite{ng}. The linear independence condition in~\cite{vaiter} involves only groups with $\xs_g\ne0$. Uniqueness alone is insufficient for (i), as illustrated by Example~\ref{ex:rank} in Appendix~\ref{app:faces}.

By Lemma~\ref{geometry}, condition \eqref{qg} holds on the initial level set for both classes of regularizers. Theorem~\ref{global} therefore gives global Q-linear convergence of the objective values without the rank condition of Theorem~\ref{rank}.

\subsection{Local convergence}\label{sec:local}
Since $\sigma$ may vary from one iteration to the next, we need a second-order estimate for $F_\sigma$ that is uniform in $\sigma$.

\begin{lemma}\label{smooth}
Under the assumptions of Lemma~\ref{geometry}, $\prox_{\sigma\Phi}$ is strongly semismooth for any $\sigma>0$. Moreover, there exist constants $\epsilon_0>0$ and $c_1\ge0$ such that, for any $\sigma\in[\underline\sigma,\overline\sigma]$, $\norm{x-\xs}\le\epsilon_0$, and $V\in\sd\prox_{\sigma\Phi}(x)$,
\begin{equation}\label{expansion}
 \norm{F_\sigma(x)-(I-V)(x-\xs)}\le c_1\norm{x-\xs}^2 .
\end{equation}
If $h$ is polyhedral, one can take $c_1=0$.
\end{lemma}
\begin{proof}
In \eqref{ls} the second term on the right of \eqref{remainder} vanishes identically. For $x,x'\in\R^n$, set $u=T_\sigma^{-1}(x)$ and $u'=T_\sigma^{-1}(x')$. Both $\norm{I-\sigma VA\T A}$ and the Lipschitz constant of $T_\sigma^{-1}$ are bounded by $1+\sigma\norm A^2$, hence uniformly bounded for $\sigma\in[\underline\sigma,\overline\sigma]$. Thus it suffices to estimate the remainder for $\prox_{\sigma h}$.

For fixed $\sigma$, the proximal mapping of a polyhedral function is piecewise affine. For \eqref{group}, the expression in \eqref{shrink} is piecewise twice continuously differentiable, since on each piece with nonzero output the denominator is bounded below by $\sigma\mu_g$. In both cases the mapping is directionally differentiable, as is also seen directly by taking one-sided derivatives on each piece. There are finitely many closed pieces, and any piece containing a point sufficiently close to $u'$ contains $u'$. Taylor expansion of a smooth selection at $u$ gives a remainder of order $O(\norm{u-u'}^2)$, which vanishes in the polyhedral case. The estimate holds for every limiting Jacobian and hence for its convex hull. Strong semismoothness of $\prox_{\sigma\Phi}$ now follows from Proposition~\ref{ssprod}.

It remains to show that the preceding estimates hold uniformly for $x'=\xs$. In the polyhedral case, $\xs+\sigma\us\in K+\sigma D_K$ is equivalent to $\xs\in K$ and $\us\in D_K$, independently of $\sigma$. If the distance of $\xs+\sigma\us$ to any of the other polyhedra were arbitrarily small, there would exist $u_j\in K+\sigma_jD_K$ such that $u_j-\xs-\sigma_j\us\to0$. Since $\prox_{\sigma_j h}$ is nonexpansive, we would have
\[
 z_j=\prox_{\sigma_j h}(u_j)\to\xs,\qquad
 (u_j-z_j)/\sigma_j\to\us .
\]
This contradicts the closedness of $K$ and $D_K$.

For \eqref{group}, suppose first that $\lambda>0$. If $i\in g$ and $\xs_i\ne0$, then $\us_i=\lambda\sign(\xs_i)+\mu_g\xs_i/\norm{\xs_g}$. Thus the distance to the nearest threshold is
\[
 |(\xs+\sigma\us)_i|-\sigma\lambda
 =\left(1+\frac{\sigma\mu_g}{\norm{\xs_g}}\right)|\xs_i|\ge|\xs_i|.
\]
If $\xs_i=0$, the distance is $\sigma\big||\us_i|-\lambda\big|$. For $\lambda=0$ the first mapping in \eqref{shrink} is the identity. Similarly, the distance of $\norm{\ST_{\sigma\lambda}(\xs_g+\sigma\us_g)}$ to $\sigma\mu_g$ is $\norm{\xs_g}$ if $\xs_g\ne0$, and $\sigma\mu_g(1-\norm{v_g})$ otherwise. All strictly positive distances are bounded away from zero uniformly in $\sigma$. The second derivatives of the smooth selections in \eqref{shrink} are uniformly bounded on the relevant pieces since $\sigma\mu_g\ge\underline\sigma\mu_g>0$. This completes the proof.
\end{proof}

\begin{theorem}\label{local}
Let $\{x_k\}$ be generated by Algorithm~\ref{alg} for \eqref{ls} under the assumptions of Lemma~\ref{geometry}. Suppose that $\ker A\cap\Ts=\{0\}$. For all sufficiently large $k$, assume that whenever $I-V_k$ is nonsingular, Step~2 computes $d_k$ and Step~3 tests $w_k$. Let $r_k=F_{\sigma_k}(\xh_k)$.
\begin{enumerate}
\item[(i)] If $h$ is polyhedral and Step~2 solves the Newton equation exactly, Algorithm~\ref{alg} terminates in finitely many iterations.
\item[(ii)] If $h$ is given by \eqref{group}, suppose that $q_k$ in \eqref{pg} is tested whenever $w_k$ is rejected and that
\begin{equation}\label{forcing}
 \norm{(I-V_k)d_k+r_k}=O(\norm{r_k}^2).
\end{equation}
Then Algorithm~\ref{alg} either terminates finitely or generates a sequence converging Q-quadratically to $\xs$.
\end{enumerate}
\end{theorem}
\begin{proof}
Suppose that an infinite sequence is generated. By Theorems~\ref{rank} and~\ref{global}, $x_k\to\xs$. Let $r=\xh-z$ as in the proof of Theorem~\ref{global}. Since $F_\sigma$ is nonexpansive and $\Xs=\{\xs\}$, it follows from \eqref{equiv} and \eqref{boundz} that
\begin{equation}\label{near}
 (1-\theta)\norm r\le\norm{x-\xs},\qquad
 \norm{\xh-\xs}\le(1+c/\underline\sigma)\norm r .
\end{equation}
In particular, $\xh_k\to\xs$ and $z_k\to\xs$.

The matrices $I-V_k$ are nonsingular with uniformly bounded inverses for all sufficiently large $k$. Indeed, let $Q_k$ define $V_k$ as in Proposition~\ref{shift}. If the claim fails, we can pass to a subsequence on which $\sigma_k\to\sigma>0$, $Q_k\to Q$, and the smallest eigenvalue of $I-V_k$ tends to zero. Since $u_k=\xh_k-\sigma_k G(z_k)$, we have $u_k\to\xs+\sigma\us$. In the polyhedral case the proof of Lemma~\ref{smooth} gives $Q\in\sd\prox_{\sigma h}(\xs+\sigma\us)$. For \eqref{group} the same inclusion follows from $\prox_{\sigma h}(u)=\sigma\prox_h(u/\sigma)$ and the closedness of the graph of the B-subdifferential of $\prox_h$. Hence \eqref{jac} yields a singular element of $\sd F_\sigma(\xs)$, contradicting Theorem~\ref{rank}.

Since $w=\xh+d$ and $r=F_\sigma(\xh)$, Lemma~\ref{smooth} gives
\begin{equation}\label{err}
 \norm{w-\xs}\le\norm{(I-V)^{-1}}
 \left(c_1\norm{\xh-\xs}^2+\norm{(I-V)d+r}\right).
\end{equation}
In case (i), $c_1=0$ and the Newton residual vanishes. Thus $w=\xs$ satisfies \eqref{accept} for all sufficiently large $k$, proving finite termination.

In case (ii), it follows from \eqref{forcing}, \eqref{near}, and \eqref{err} that $\norm{w-\xs}=O(\norm r^2)$. If \eqref{accept} fails, let $q=\prox_{\tau h}(w-\tau G(w))$. By the Lipschitz continuity of this mapping and the optimality of $\xs$, $\norm{q-\xs}=O(\norm r^2)$. Furthermore,
\[
 (w-q)/\tau+G(q)-G(w)\in\partial\Phi(q).
\]
Since $\tau>0$ is fixed, convexity gives
\[
 \Phi(q)-\Phi(\xs)\le
 (\tau^{-1}+\norm A^2)\norm{w-q}\norm{q-\xs}=O(\norm r^4).
\]
As $\beta>0$ and $\sigma\le\overline\sigma$, $q$ satisfies \eqref{accept} for all sufficiently large $k$. In either case we have $\norm{x_{k+1}-\xs}=O(\norm{x_k-\xs}^2)$ by \eqref{near}.
\end{proof}

By \eqref{residual}, it suffices for \eqref{forcing} to have $\norm{H_k s_k+D_k r_k}=O(\norm{r_k}^2)$ in \eqref{solve}. The tolerance $\theta$ for the proximal subproblem remains fixed in both Theorems~\ref{global} and~\ref{local}. For polyhedral $h$, Appendix~\ref{app:faces} gives a bound on the number of iterations.

Even an exact Newton step can fail to satisfy \eqref{accept} arbitrarily close to a solution, as Example~\ref{ex:reject} shows.

\begin{example}\label{ex:reject}
Let $A=I_2$, $\sigma=1$, $h(x)=\lambda\norm x_1+\norm x_2$ with $\lambda\ge0$, and
\[
 u=(1,1)\T/\sqrt2,\qquad e=(1,-1)\T/\sqrt2,\qquad b=u+\lambda(1,1)\T .
\]
Since $b\in\partial h(0)$, the unique solution is zero, and the matrix in \eqref{rankmat} consists of the single column $u$. For $0<c<1$ and $x=t(cu+e)$, $t>0$, put $a=\norm{u+x}$ and $v=(u+x)/a$. For all sufficiently small $t$, direct calculation gives
\[
 z=\prox_\Phi(x)=\tfrac12(a-1)v,\qquad (\prox_\Phi)'(x)=\tfrac12[(1-a^{-1})I+a^{-1}vv\T].
\]
Solving \eqref{newt} along $v$ and on its orthogonal complement gives the trial point $w=x+d$, where
\[
 w=(u\T v-1)v+\frac{a-1}{a+1}(I-vv\T)u
   =-\tfrac12t^2(u+ce)+O(t^3).
\]
Both components of $w$ are negative, whereas those of $z=ctu/2+O(t^2)$ are positive. Consequently,
\begin{align*}
 \Phi(w)-\Phi(0)&=\big[(\sqrt{1+c^2}+1)/2+\sqrt2\lambda\big]t^2+O(t^3),\\
 \Phi(z)-\Phi(0)&=c^2t^2/8+O(t^3),\qquad
 \norm{x-z}^2=(1+c^2/4)t^2+O(t^3).
\end{align*}
For any $\beta<1$, the coefficient of $t^2$ in $\Phi(w)-\Phi(z)-\beta\norm{x-z}^2$ is positive at $c=0$ and hence for all sufficiently small fixed $c>0$. Thus the exact Newton iterate fails to satisfy \eqref{accept} for all sufficiently small $t>0$. In this case $\norm z$ is of order $t$, while $\tau=1$ gives $q=\prox_h(b)=0$.
\end{example}

\section{Implementation of SSN-PP}\label{sec:impl}
For the three lasso models, both Newton systems involve only the columns of $A$ selected by the generalized derivative $Q$ of $\prox_{\sigma h}$. The number of these columns largely determines the cost of the inner iteration~\cite{Li18,sgl}. By \eqref{solve}, we can form the Newton trial point $w=\xh+d=z+Ds$ directly from $z$ and $s$.

\subsection{Reduction to the active variables}
Let $z=\prox_{\sigma h}(u)$ and consider first the weighted lasso. We set $S=\supp z$ and choose $Q$ to be the diagonal matrix with ones on $S$ and zeros elsewhere. In particular, we choose the zero derivative when $|u_i|=\sigma\lambda_i$. Then the equations for $\Delta y$ and $w$ reduce to
\begin{align}
 (I+\sigma A_S A_S\T)\Delta y&=-\nabla\psi(y),\label{lassoin}\\
 A_S\T A_S w_S&=A_S\T b-\lambda_S\odot\sign(z_S),\qquad w_{S^c}=0,\label{lassoeqn}
\end{align}
where $\odot$ denotes componentwise multiplication. To obtain \eqref{lassoeqn}, use $(u_i-z_i)/\sigma=\lambda_i\sign(z_i)$ for $i\in S$ in \eqref{solve}. Equivalently, on the subspace $w_{S^c}=0$, one replaces the absolute value of each $w_i$, $i\in S$, by $\sign(z_i)w_i$ and minimizes the resulting quadratic function. This is closely related to active set methods \cite{HIK02}. The test \eqref{accept} uses the actual value of $h(w)$ even if a sign changes.

For \eqref{group}, let $\mathcal A=\{g:z_g\ne0\}$. If $\lambda=0$ we take $S=\bigcup_{g\in\mathcal A}g$, and otherwise we take $S=\supp z$. We choose the zero block for every $g\notin\mathcal A$, including the case of equality in the group threshold in \eqref{shrink}. For $\lambda>0$ we also choose the zero derivative of soft thresholding at $|u_i|=\sigma\lambda$, even in a nonzero group. Restricting each block to the selected coordinates, we define
\begin{equation}\label{Lambda}
 \Lambda=\operatorname{blkdiag}_{g\in\mathcal A}
 \left[\frac{\mu_g}{\norm{z_g}}
 \left(I-\frac{z_gz_g\T}{\norm{z_g}^2}\right)\right].
\end{equation}
This is the Hessian of the sum of the group norms with weights $\mu_g$ on the selected subspace at $z$. By \eqref{Qg}, the principal submatrix of $Q$ indexed by $S$ satisfies
\[
 Q_S=(I+\sigma\Lambda)^{-1}.
\]
Thus $D_S=Q_S^{1/2}$ can be applied by scaling the component orthogonal to $z_g$ in each group by $(1+\sigma\mu_g/\norm{z_g})^{-1/2}$ and leaving the component parallel to $z_g$ unchanged. In particular, the reduced system in \eqref{solve} satisfies
\[
 H_S=I-Q_S+\sigma D_S A_S\T A_S D_S
     =\sigma D_S(A_S\T A_S+\Lambda)D_S .
\]
Since $D_S$ is positive definite, \eqref{solve} is equivalent to
\begin{equation}\label{active}
 (A_S\T A_S+\Lambda)(w_S-z_S)=-(\xh-z)_S/\sigma,\qquad w_{S^c}=0 .
\end{equation}
With $\Lambda=0$, this formula also gives \eqref{lassoeqn}. Related subspace methods for group regularization are discussed in \cite{farsa}.

\begin{table}[!ht]
\caption{Coefficient matrices of the two Newton systems. Only the principal submatrix indexed by $S$ is needed for the outer iteration. In the last row the positive scaling in \eqref{active} has been removed.}\label{tab:linear}
\centering\small
\renewcommand{\arraystretch}{1.17}
\begin{tabular*}{\linewidth}{@{\extracolsep{\fill}}lll@{}}
\toprule
 & Lasso & Group lasso and sparse group lasso\\
\midrule
$Q_S$ & $I$ & $(I+\sigma\Lambda)^{-1}$\\
Inner iteration & $I+\sigma A_S A_S\T$ & $I+\sigma A_S Q_S A_S\T$\\
Outer iteration & $\sigma A_S\T A_S$ & $I-Q_S+\sigma D_S A_S\T A_S D_S$\\
Equivalent system & $A_S\T A_S$ & $A_S\T A_S+\Lambda$\\
\bottomrule
\end{tabular*}
\end{table}

\subsection{Solution of the linear systems}
Table~\ref{tab:linear} summarizes the matrices to be used in the two Newton iterations. In the inner iteration we may solve a system of order $m$ or, by the Sherman--Morrison--Woodbury formula, one of order $|S|$. For large problems we use an iterative solver requiring only matrix-vector products. For the lasso, \eqref{lassoeqn} can be solved by a Cholesky factorization if $A_S$ has full column rank. In particular, we omit the outer Newton step when $|S|>m$.

For the group models the matrix in \eqref{active} can be positive definite even when $|S|>m$. Let the columns of $U$ be the vectors $z_g/\norm{z_g}$, $g\in\mathcal A$, extended by zeros to $S$. Since $\ker\Lambda=\operatorname{range}U$, positive definiteness is equivalent to $A_SU$ having full column rank. When $|S|$ is large, we eliminate the components orthogonal to the columns of $U$.

Let $\Delta w_S=w_S-z_S=(Ds)_S$, $v=(\xh-z)_S/\sigma$, and $t=A_S\Delta w_S$. Projecting \eqref{active} onto $\ker\Lambda$ and its orthogonal complement gives
\[
 (A_SU)\T t=-U\T v,\qquad \Delta w_S=U\alpha-\Lambda^\dagger(v+A_S\T t),
 \qquad \alpha=U\T\Delta w_S ,
\]
where $\dagger$ denotes the Moore--Penrose inverse. The blocks of $\Lambda^\dagger$ are obtained by replacing $\mu_g/\norm{z_g}$ in \eqref{Lambda} by $\norm{z_g}/\mu_g$. Setting $C=A_SU$ and $M=I+A_S\Lambda^\dagger A_S\T$, we obtain
\begin{align*}
 C\T M^{-1}C\alpha&=-U\T v+C\T M^{-1}A_S\Lambda^\dagger v,\\
 Mt&=C\alpha-A_S\Lambda^\dagger v .
\end{align*}
The matrices $M$ and $C\T M^{-1}C$ are of orders $m$ and $|\mathcal A|$, respectively. We use Cholesky factorizations to solve these systems. For small $|S|$ we solve \eqref{solve} directly on $S$, thereby avoiding division by small group norms. In both cases the residual is computed for the scaled system \eqref{solve}.

\section{Numerical experiments}\label{sec:exp}
We compare SSN-PP (Algorithm~\ref{alg}) with SSNAL and restarted FISTA (FISTA-r) on the lasso, group lasso (GL), and sparse group lasso (SGLasso). A MATLAB implementation of SSN-PP and one example for each model are available at \url{https://github.com/KKDeng/SSN-PP}. We use the SSNAL implementations of Li, Sun, and Toh~\cite{Li18,Suite} and Zhang et~al.~\cite{sgl,groupcode}. For FISTA~\cite{BT09} we use the gradient restart of O'Donoghue and Cand\`es~\cite{OC15}. For the lasso we also include an adaptation of the regularized semismooth Newton method with projection steps (ASSN) of Xiao et~al.~\cite{XLWZ18}. ASSN applies Newton's method to the forward--backward equation. All methods start from zero.

In the timing tests, SSN-PP uses $\theta=0.2$, $\beta=0.4$, and an adaptive proximal parameter $\sigma_k$.

\emph{Stopping criterion.}
Following Lin et~al.~\cite[sections~5.2--5.3]{LLST19}, we use the relative KKT residual, dual infeasibility, and relative duality gap. For all methods we recover the dual variables from the primal iterate $x$ by setting
\[
 y=b-Ax,\qquad u=A\T y,\qquad v=\Pi_{\partial h(0)}(u)=u-\prox_h(u),
\]
where $\Pi_{\partial h(0)}$ denotes the Euclidean projection onto $\partial h(0)$. The last equality follows from Moreau's decomposition since $h$ is the support function of $\partial h(0)$. With $d(y)=\ip by-\tfrac12\norm y^2$, we compute
\[
 \eta_{\rm KKT}=\frac{\norm{x-\prox_h(x+u)}}{1+\norm x+\norm u},\qquad
 \eta_{\rm D}=\frac{\norm{u-v}}{1+\norm v},\qquad
 \eta_{\rm gap}=\frac{|\Phi(x)-d(y)|}{1+|\Phi(x)|+|d(y)|}.
\]
We stop when
\begin{equation}\label{kkt}
 \eta(x):=\max\{\eta_{\rm KKT},\eta_{\rm D},\eta_{\rm gap}\}\le 10^{-6}.
\end{equation}
After each run we independently evaluate $\eta(x)$ from the returned solution and the original data.

\emph{Computing times.}
We used MATLAB R2022b on a shared machine with AMD EPYC 9654 processors and one computational thread per process. For each problem we ran the methods three times in the same process, varying their order. We report the median elapsed time, including scaling and stopping tests. We exclude data generation, common preprocessing (QR factorization and spectral estimation), and the independent final check. For random lasso problems with $m\ge1000$, we limited SSNAL to 5000 outer iterations and SSN-PP to 70 outer iterations or 600 seconds, whichever came first.

\subsection{Test problems}\label{data}
In the random timing tests, except for the SuiteLasso example, the rows of $A$ are independent Gaussian vectors with mean zero and covariance matrix $\Sigma/m$, where $\Sigma_{ij}=\gamma^{|i-j|}$ and $\Sigma_{ii}=1$. We set $b=Ax_{\rm true}+e$, where $e$ is a Gaussian random vector scaled to a prescribed fraction of $\norm{Ax_{\rm true}}$.

\emph{Lasso.}
We set $\lambda=\rho\norm{A\T b}_\infty$. After running the experiments we restricted the comparison to $\rho\in\{10^{-1},10^{-2},10^{-3}\}$ for all methods. For each lasso matrix size in Table~\ref{tab:random} and each $\gamma\in\{0,0.9\}$, we generate three independent pairs $(A,b)$ and use each pair for all three values of $\rho$. The $m/10$ nonzero entries of $x_{\rm true}$ are standard normal random variables with uniformly distributed support. The relative noise level is $1\%$.

The original set comprises these 72 random problems, the $50\times50000$ SuiteLasso example with $\rho=10^{-3}$, and three values of $\rho$ for each of the UCI data sets Pyrim and CT~\cite{Suite}. The SuiteLasso example uses an unscaled standard Gaussian matrix and no noise. The first 5000 entries of $x_{\rm true}$ are $1.2\sqrt{2\log n}$ and the rest are zero. For CT all methods use a thin QR factorization. On Pyrim, SSNAL and SSN-PP multiply column $j$ and its penalty weight by $1/\max(1,\norm{A_j})$.

After selecting the parameters of SSN-PP on a subset of the original problems, we generated 36 further random problems. For each $\gamma$ we used two new pairs $(A,b)$ at each of $m=200,500$ and one at each of $m=1000,2000$.

\emph{Group lasso and sparse group lasso.}
We take $\lambda=\alpha t$ and $\mu_g=t w_g$ in \eqref{group}, with $\alpha=0$ for GL and $\alpha=0.4$ for SGLasso. We set $t=\rho t_{\max}$, where
\[
 t_{\max}=\min\{t\ge0:\norm{\ST_{\alpha t}(A_g\T b)}\le t w_g\ \text{for all }g\in\mathcal G\}
\]
is the smallest parameter for which zero is optimal. For groups of equal size $k$, we use weights $\sqrt{k}$ and set $\rho\in\{0.25,0.05\}$. The three choices of $(m,n,k)$ are $(200,2000,10)$, $(500,6000,20)$, and $(800,16000,10)$. We generate two independent pairs $(A,b)$ for each $\gamma\in\{0,0.85\}$ and each size. For the three sizes, respectively, we select 3, 4, and 12 groups at random, generate standard normal entries in these groups, and independently set each entry to zero with probability $0.4$. The relative noise level is $1\%$.

This gives 24 randomly generated problems for each model. We also use the expanded Pyrim matrix of size $74\times201376$ without column scaling. The grouping routine in \cite{groupcode} gives 671 groups with weight $\sqrt{|g|}$ for the first group and $\sqrt{|g|-1}$ for the others. After the initial runs on Pyrim, we selected $\rho\in\{0.50,0.75,0.90\}$ for both models.

We consider 12 additional GL problems with groups of different sizes. We generate six problems for each of the two choices $(m,|\mathcal G|)=(320,100)$ and $(640,400)$. We choose the group sizes independently and uniformly from the integers between 4 and 28, use a random permutation of the coordinates, and set $w_g=\sqrt{|g|}$. We generate dense Gaussian coefficients in $\lceil0.2m/\bar k\rceil$ randomly selected groups, where $\bar k$ is the mean group size. We set $\gamma=0.5$, $\rho=0.1$, and the relative noise level to $2\%$.

\subsection{Computational results}\label{results}
\begin{figure}[!ht]
\centering
\includegraphics[width=\linewidth]{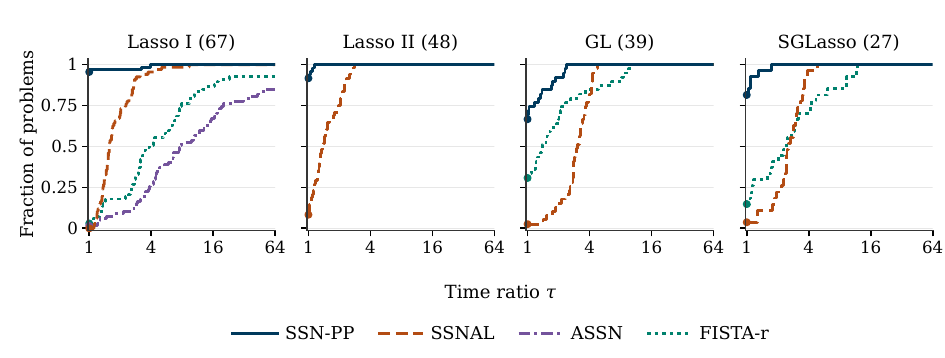}
\caption{Performance profiles~\cite{DM02}. At $\tau$ each curve gives the fraction of all problems in the set solved within $\tau$ times the smallest median time for that problem. An unsuccessful run gives that method an infinite time ratio on the problem.}\label{fig:profiles}
\end{figure}

In Table~\ref{tab:summary} and Figure~\ref{fig:profiles}, we divide the 115 lasso problems by size. Lasso~I comprises the 67 problems with $\min(m,n)\le500$, including the SuiteLasso and UCI examples. Lasso~II comprises the 48 random problems with $m=1000$ or $2000$. We report timings for all four methods on Lasso~I and for SSNAL and SSN-PP on Lasso~II. For GL and SGLasso we tested FISTA-r, SSNAL, and SSN-PP.

For Lasso~I and both group models, a method solved a problem if it satisfied \eqref{kkt} within 30 seconds in each of the three runs. FISTA-r and ASSN also had a limit of 20000 iterations. For Lasso~II we used the original paired runs. We used up to 18, 12, and 10 concurrent processes for Lasso~I, Lasso~II, and the group problems, respectively.

\begin{table}[!ht]
\caption{Of the $N$ problems in each set, $N_c$ were solved by all methods tested. On these $N_c$ problems we report the maximum residual $\eta_{\max}$ over all runs and the mean and median of the per-problem median times. Boldface indicates the smallest $\eta_{\max}$, mean time, and median time in each set.}\label{tab:summary}
\centering\footnotesize
\setlength{\tabcolsep}{2pt}
\begin{tabular*}{\linewidth}{@{\extracolsep{\fill}}llrrrrrr@{}}
\toprule
Set & Method & $N$ & Solved & $\eta_{\max}$ & $N_c$ & Mean (s) & Median (s)\\
\midrule
Lasso I & FISTA-r & 67 & 63 & $9.999\!\times\!10^{-7}$ & 57 & 1.179 & 0.2187 \\
 & ASSN &  & 57 & $9.94\!\times\!10^{-7}$ &  & 2.967 & 0.4510 \\
 & SSNAL &  & 67 & $8.95\!\times\!10^{-7}$ &  & 0.3852 & 0.1159 \\
 & SSN-PP &  & 67 & {\boldmath$8.04\!\times\!10^{-7}$} &  & \textbf{0.2314} & \textbf{0.0803} \\
\addlinespace[2.5pt]
Lasso II & SSNAL & 48 & 48 & $9.67\!\times\!10^{-7}$ & 48 & 36.24 & 18.03 \\
 & SSN-PP &  & 48 & {\boldmath$9.34\!\times\!10^{-7}$} &  & \textbf{30.01} & \textbf{11.94} \\
\addlinespace[2.5pt]
GL & FISTA-r & 39 & 39 & $9.99\!\times\!10^{-7}$ & 39 & 0.5188 & 0.1654 \\
 & SSNAL &  & 39 & {\boldmath$9.16\!\times\!10^{-7}$} &  & 0.6093 & 0.2782 \\
 & SSN-PP &  & 39 & $9.52\!\times\!10^{-7}$ &  & \textbf{0.2180} & \textbf{0.1252} \\
\addlinespace[2.5pt]
SGLasso & FISTA-r & 27 & 27 & $9.98\!\times\!10^{-7}$ & 27 & 0.7718 & 0.1662 \\
 & SSNAL &  & 27 & $9.75\!\times\!10^{-7}$ &  & 0.6835 & 0.2596 \\
 & SSN-PP &  & 27 & {\boldmath$9.08\!\times\!10^{-7}$} &  & \textbf{0.2374} & \textbf{0.1007} \\
\bottomrule
\end{tabular*}
\end{table}

SSNAL and SSN-PP solved all 181 problems. On Lasso~I, FISTA-r and ASSN reached the time limit on the SuiteLasso example and the three Pyrim problems. ASSN also reached the limit on six random problems with $m=500$ and $\rho=10^{-3}$. All three methods solved every group problem. SSN-PP had the smallest mean and median times in each set in Table~\ref{tab:summary}.

The mean time of SSN-PP was about $60\%$ of that of SSNAL on the common set for Lasso~I and $83\%$ on Lasso~II. For example, at $m=2000$ and $\rho=10^{-2}$, SSNAL and SSN-PP took 37.13 and 36.22 seconds on average (Table~\ref{tab:random}). At $\rho=10^{-1}$ the corresponding times were 15.22 and 7.21 seconds.

\begin{table}[!ht]
\caption{Random problems. Times (in seconds) and support sizes ($\mathrm{nnz}$, for SSN-PP) are averages over the $N_c$ problems solved by all methods tested in a row. Boldface indicates the shortest time. A dash denotes a method not tested. For unequal group sizes, the ranges give the observed $n$ and the prescribed bounds on $k$.}\label{tab:random}
\centering\footnotesize
\setlength{\tabcolsep}{1.1pt}
\begin{tabular*}{\linewidth}{@{\extracolsep{\fill}}lrrrrrrrrrrr@{}}
\toprule
Model & $m$ & $n$ & $k$ & $\rho$ & $N$ & $N_c$ & $\mathrm{nnz}$ & FISTA-r & ASSN & SSNAL & SSN-PP\\
\midrule
Lasso & 200 & 2000 & -- & $10^{-1}$ & 10 & 10 & 26.4 & 0.0441 & 0.0367 & 0.0178 & \textbf{0.0076} \\
 &  &  &  & $10^{-2}$ & 10 & 10 & 42.4 & 0.0748 & 0.1941 & 0.0494 & \textbf{0.0349} \\
 &  &  &  & $10^{-3}$ & 10 & 10 & 148.1 & 0.1703 & 1.906 & 0.1195 & \textbf{0.0840} \\
\addlinespace[2pt]
 & 500 & 10000 & -- & $10^{-1}$ & 10 & 10 & 51.5 & 1.474 & 1.105 & 0.2873 & \textbf{0.1036} \\
 &  &  &  & $10^{-2}$ & 10 & 10 & 107.5 & 2.801 & 6.685 & 0.7468 & \textbf{0.4779} \\
 &  &  &  & $10^{-3}$ & 10 & 4 & 385.8 & 5.218 & 17.46 & 2.433 & \textbf{1.524} \\
\addlinespace[2pt]
 & 1000 & 50000 & -- & $10^{-1}$ & 8 & 8 & 142.0 & -- & -- & 4.010 & \textbf{1.815} \\
 &  &  &  & $10^{-2}$ & 8 & 8 & 286.5 & -- & -- & 8.291 & \textbf{6.031} \\
 &  &  &  & $10^{-3}$ & 8 & 8 & 831.6 & -- & -- & 24.81 & \textbf{18.95} \\
\addlinespace[2pt]
 & 2000 & 100000 & -- & $10^{-1}$ & 8 & 8 & 269.8 & -- & -- & 15.22 & \textbf{7.214} \\
 &  &  &  & $10^{-2}$ & 8 & 8 & 601.1 & -- & -- & 37.13 & \textbf{36.22} \\
 &  &  &  & $10^{-3}$ & 8 & 8 & 1635.6 & -- & -- & 127.99 & \textbf{109.82} \\
\midrule
GL & 200 & 2000 & 10 & 0.25 & 4 & 4 & 25.0 & 0.0102 & -- & 0.0171 & \textbf{0.0067} \\
 &  &  &  & 0.05 & 4 & 4 & 97.5 & \textbf{0.0233} & -- & 0.0555 & 0.0246 \\
\addlinespace[2pt]
 & 500 & 6000 & 20 & 0.25 & 4 & 4 & 70.0 & 0.0874 & -- & 0.1442 & \textbf{0.0430} \\
 &  &  &  & 0.05 & 4 & 4 & 170.0 & 0.2027 & -- & 0.4623 & \textbf{0.2006} \\
\addlinespace[2pt]
 & 800 & 16000 & 10 & 0.25 & 4 & 4 & 112.5 & 0.9787 & -- & 0.6973 & \textbf{0.2353} \\
 &  &  &  & 0.05 & 4 & 4 & 455.0 & 1.885 & -- & 2.947 & \textbf{1.024} \\
\addlinespace[2pt]
 & 320 & 1484--1674 & 4--28 & 0.10 & 6 & 6 & 70.3 & \textbf{0.0167} & -- & 0.0710 & 0.0326 \\
\addlinespace[2pt]
 & 640 & 6308--6594 & 4--28 & 0.10 & 6 & 6 & 139.7 & 0.2900 & -- & 0.8614 & \textbf{0.2439} \\
\midrule
SGLasso & 200 & 2000 & 10 & 0.25 & 4 & 4 & 20.5 & 0.0121 & -- & 0.0160 & \textbf{0.0066} \\
 &  &  &  & 0.05 & 4 & 4 & 74.2 & 0.0242 & -- & 0.0548 & \textbf{0.0205} \\
\addlinespace[2pt]
 & 500 & 6000 & 20 & 0.25 & 4 & 4 & 56.5 & 0.0910 & -- & 0.1344 & \textbf{0.0553} \\
 &  &  &  & 0.05 & 4 & 4 & 111.8 & 0.2447 & -- & 0.4282 & \textbf{0.1880} \\
\addlinespace[2pt]
 & 800 & 16000 & 10 & 0.25 & 4 & 4 & 80.8 & 0.9456 & -- & 0.7376 & \textbf{0.1962} \\
 &  &  &  & 0.05 & 4 & 4 & 329.2 & 2.068 & -- & 3.025 & \textbf{0.9406} \\
\bottomrule
\end{tabular*}
\end{table}

\newpage
On the 36 lasso problems generated after fixing the parameters, the sums of the median times were 467.73 seconds for SSNAL and 410.05 seconds for SSN-PP. On the 79 original problems the corresponding totals were 1315.80 and 1059.13 seconds. For GL, FISTA-r had the smallest mean time in two rows of Table~\ref{tab:random}, including the problems with unequal group sizes and $m=320$. For SGLasso, SSN-PP had the smallest mean time at each size and both values of $\rho$.

On CT, FISTA-r took the least time at the two larger values of $\rho$ (Table~\ref{tab:data}). On Pyrim, SSN-PP was faster than SSNAL for the lasso. At $\rho=0.50$, the times were nearly equal for GL, and SSNAL was faster for SGLasso. At $\rho=0.75$ and $0.90$, SSN-PP took two outer iterations for both models, compared with four for SSNAL, and reduced the time by $21$--$35\%$. At all three values of $\rho$, both models had 210 nonzero coefficients in one group.

\begin{table}[!ht]
\caption{Median times in seconds. The shortest time in each row is in bold. TL denotes the 30-second limit and a dash denotes a method not tested.}\label{tab:data}
\centering\footnotesize
\setlength{\tabcolsep}{2pt}
\begin{tabular*}{\linewidth}{@{\extracolsep{\fill}}llrrrrrr@{}}
\toprule
Data set & Model & $\rho$ & $\mathrm{nnz}$ & FISTA-r & ASSN & SSNAL & SSN-PP\\
\midrule
SuiteLasso & Lasso & $10^{-3}$ & 50 & TL & TL & 0.2639 & \textbf{0.2217} \\
\addlinespace[2pt]
Pyrim & Lasso & $10^{-1}$ & 21 & TL & TL & 1.082 & \textbf{0.9117} \\
 &  & $10^{-2}$ & 48 & TL & TL & 1.934 & \textbf{1.616} \\
 &  & $10^{-3}$ & 73 & TL & TL & 2.720 & \textbf{2.148} \\
\addlinespace[2pt]
CT & Lasso & $10^{-1}$ & 1 & \textbf{0.0003} & 0.0020 & 0.0028 & 0.0012 \\
 &  & $10^{-2}$ & 1 & \textbf{0.0003} & 0.0022 & 0.0017 & 0.0011 \\
 &  & $10^{-3}$ & 14 & 0.6865 & 0.0374 & 0.0113 & \textbf{0.0097} \\
\addlinespace[2pt]
Pyrim & GL & 0.90 & 210 & 1.039 & -- & 0.2242 & \textbf{0.1587} \\
 &  & 0.75 & 210 & 1.603 & -- & 0.2989 & \textbf{0.1948} \\
 &  & 0.50 & 210 & 3.000 & -- & \textbf{0.3482} & 0.3501 \\
\addlinespace[2pt]
Pyrim & SGLasso & 0.90 & 210 & 1.116 & -- & 0.2326 & \textbf{0.1821} \\
 &  & 0.75 & 210 & 2.241 & -- & 0.3058 & \textbf{0.2405} \\
 &  & 0.50 & 210 & 3.940 & -- & \textbf{0.3296} & 0.3594 \\
\bottomrule
\end{tabular*}
\end{table}

\clearpage
\raggedbottom
\subsection{Outer and inner iterations}\label{workcounts}
Each outer iteration of SSNAL or SSN-PP solves one subproblem by a semismooth Newton method. We count one inner iteration each time this method computes a search direction, irrespective of the number of linear solver iterations or line search trials. A stopping test alone contributes zero.

\begin{table}[!ht]
\caption{Mean iteration counts. The last three pairs of rows group the 108 random lasso problems by $\rho$.}\label{tab:counts}
\centering\footnotesize
\setlength{\tabcolsep}{2pt}
\begin{tabular*}{\linewidth}{@{\extracolsep{\fill}}lrlrrr@{}}
\toprule
& & & Outer iterations & Inner iterations & Inner iterations\\
Problems & $N$ & Method & per problem & per problem & per subproblem\\
\midrule
Lasso & 115 & SSNAL & 17.51 & 59.55 & 3.40 \\
 &  & SSN-PP & 9.79 & 56.69 & 5.79 \\
\addlinespace[2pt]
GL & 39 & SSNAL & 11.10 & 14.31 & 1.29 \\
 &  & SSN-PP & 4.97 & 11.13 & 2.24 \\
\addlinespace[2pt]
SGLasso & 27 & SSNAL & 10.89 & 15.41 & 1.41 \\
 &  & SSN-PP & 4.67 & 11.07 & 2.37 \\
\midrule
$\rho=10^{-1}$ & 36 & SSNAL & 14.06 & 24.64 & 1.75 \\
 &  & SSN-PP & 5.31 & 19.97 & 3.76 \\
\addlinespace[2pt]
$\rho=10^{-2}$ & 36 & SSNAL & 17.08 & 43.72 & 2.56 \\
 &  & SSN-PP & 8.69 & 45.28 & 5.21 \\
\addlinespace[2pt]
$\rho=10^{-3}$ & 36 & SSNAL & 22.28 & 115.06 & 5.16 \\
 &  & SSN-PP & 14.94 & 107.92 & 7.22 \\
\bottomrule
\end{tabular*}
\end{table}

The GL results in Table~\ref{tab:counts} illustrate the two ways of averaging inner iterations. SSN-PP solved 194 subproblems in 434 inner iterations on 39 problems. This gives $434/39=11.13$ inner iterations per problem and $434/194=2.24$ per subproblem. For all three models, SSN-PP required more inner iterations per subproblem on average, but solved fewer subproblems and used fewer inner iterations in total.

On the random lasso problems, SSN-PP accepted a Newton point $w_k$ at least once on 34, 36, and 24 of the 36 problems at $\rho=10^{-1},10^{-2},10^{-3}$, respectively. It accepted at least one Newton point on every group problem. The proximal gradient refinement $q_k$ was selected in 9 of the 194 GL iterations and 8 of the 126 SGLasso iterations.

\subsection{Convergence histories}\label{histories}
\begin{figure}[!ht]
\centering
\includegraphics[width=0.93\linewidth]{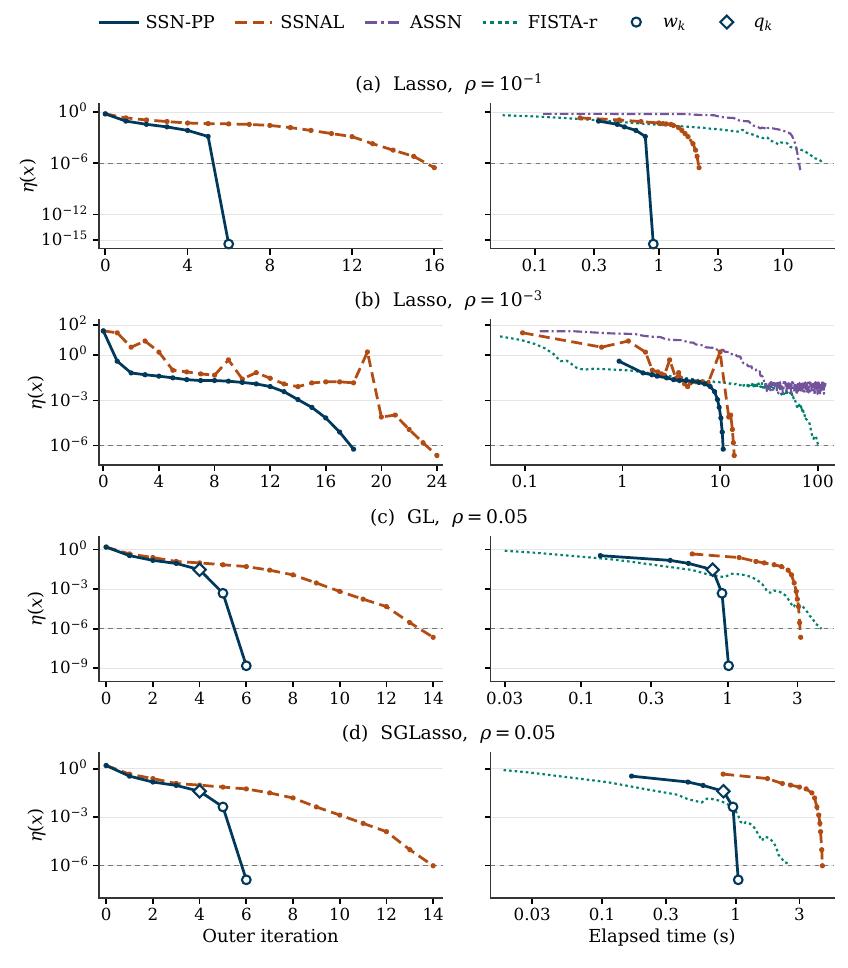}
\caption{Maximum residual against outer iteration for SSNAL and SSN-PP (left) and elapsed time for all applicable methods (right). The time axis is logarithmic and starts at the first update. Circles and diamonds identify the SSN-PP updates $w_k$ and $q_k$ in \eqref{update}. The horizontal dashed line marks $10^{-6}$. In (b), ASSN reached the 120-second limit for these runs.}\label{fig:histories}
\end{figure}

For Figure~\ref{fig:histories} we recorded the iterates and evaluated \eqref{kkt} after each run. The two Lasso~II examples share the same data ($1000\times50000$, $\gamma=0.9$, seed 101), as do the group examples ($800\times16000$, $\gamma=0.85$, $k=10$, seed 6321).

In Figure~\ref{fig:histories}(a), SSN-PP accepted its first Newton point on the sixth update, reducing $\eta$ from $1.4\times10^{-3}$ to $3.5\times10^{-16}$. At the smaller value of $\rho$ in (b), all 18 SSN-PP updates were proximal points. SSNAL required 24 updates. In (c) and (d), the fourth update used $q_k$ and the next two used $w_k$. Both runs ended after six updates, compared with 14 for SSNAL.

\subsection{Finite termination and local quadratic convergence}\label{known}
We illustrate the two conclusions of Theorem~\ref{local}. For the lasso we examine the last Newton step. For GL and SGLasso we track the error ratios associated with Q-quadratic convergence. We prescribed a solution $\xs\in\R^{80}$ and chose $\us\in\partial h(\xs)$. We set
\[
 A=\begin{bmatrix}\us\T\\ B\end{bmatrix},\qquad b=A\xs+\mathbf e_1,\qquad
 B\in\R^{31\times80},\quad B_{ij}\sim N(0,1/31),
\]
where the entries of $B$ are independent and $\mathbf e_1$ is the first coordinate vector. Thus $A\T(b-A\xs)=\us$.

\FloatBarrier
We generated $B$ once with MATLAB seed 47 and used 20 consecutive groups of four coordinates. The first four groups of $\xs$ were multiples of $(1,-0.75,0.5,-0.25)\T$ with factors $1,0.8,0.6,0.4$, respectively. We set the third entry of each of these groups to zero for the lasso and SGLasso. The other groups were zero. We used $(\lambda,\mu)=(0.2,0),(0,0.3),(0.08,0.3)$, respectively, for the lasso, GL, and SGLasso, with $\mu_g=\mu$. We chose $\us_g=\lambda\operatorname{sign}(\xs_g)+\mu\xs_g/\norm{\xs_g}$ on nonzero groups, with $\operatorname{sign}(0)=0$, and $\us_g=0$ otherwise. The smallest singular values of $A$ restricted to $\Ts$ were $0.519$, $0.914$, and $0.930$, respectively.

We set $x_0=0$, $\sigma_k=1$, $\theta=0.2$, and $\beta=0.4$. We used direct solvers and stopped at $\eta(x_k)\le10^{-14}$. For the group models, $\norm{(I-V_k)d_k+r_k}/\norm{r_k}^2$ in \eqref{forcing} was below $0.005$ at every trial.

\begin{table}[!ht]
\caption{Iterates $x_k$ in \eqref{update} and errors $e_k=\norm{x_k-\xs}$ for Algorithm~\ref{alg} with $\sigma_k=1$. The final error for each problem is in bold.}\label{tab:localerrors}
\centering\footnotesize
\setlength{\tabcolsep}{2pt}
\begin{tabular*}{\linewidth}{@{\extracolsep{\fill}}rcrcrcr@{}}
\toprule
& \multicolumn{2}{c}{Lasso} & \multicolumn{2}{c}{GL} & \multicolumn{2}{c}{SGLasso}\\
\cmidrule(lr){2-3}\cmidrule(lr){4-5}\cmidrule(lr){6-7}
$k$ & $x_k$ & $e_k$ & $x_k$ & $e_k$ & $x_k$ & $e_k$\\
\midrule
0 & $0$ & $1.87$ & $0$ & $2.01$ & $0$ & $1.87$ \\
1 & $z_{0}$ & $0.979$ & $w_{0}$ & $0.872$ & $w_{0}$ & $0.0759$ \\
2 & $z_{1}$ & $0.511$ & $z_{1}$ & $0.415$ & $w_{1}$ & $4.19\!\times\!10^{-5}$ \\
3 & $w_{2}$ & {\boldmath$3.71\!\times\!10^{-16}$} & $w_{2}$ & $4.21\!\times\!10^{-3}$ & $w_{2}$ & $2.76\!\times\!10^{-10}$ \\
4 &  &  & $w_{3}$ & $2.68\!\times\!10^{-6}$ & $q_{3}$ & {\boldmath$5.16\!\times\!10^{-16}$} \\
5 &  &  & $w_{4}$ & $1.88\!\times\!10^{-12}$ &  &  \\
6 &  &  & $z_{5}$ & $1.35\!\times\!10^{-12}$ &  &  \\
7 &  &  & $z_{6}$ & $1.01\!\times\!10^{-12}$ &  &  \\
8 &  &  & $w_{7}$ & {\boldmath$3.51\!\times\!10^{-16}$} &  &  \\
\bottomrule
\end{tabular*}
\end{table}

\FloatBarrier
For the lasso, $z_2$ had the same support $S$ and signs as $\xs$. Hence the optimality conditions for $\xs$ on $S$ coincide with \eqref{lassoeqn}. Since $A_S$ has full column rank $12$, the Newton system gives $w_2=\xs$ in exact arithmetic. In our computation this step reduced the error from $0.511$ to $3.71\times10^{-16}$ (Table~\ref{tab:localerrors}).

For GL the ratios $e_{k+1}/e_k^2$ at $k=3,4$ were $0.151$ and $0.261$. For SGLasso, the ratios at $k=1,2$ were $0.0073$ and $0.157$. These values are consistent with local quadratic convergence.

\FloatBarrier
\flushbottom
\section{Concluding remarks}
SSN-PP uses the second-order information obtained in solving a proximal subproblem to accelerate the proximal point iteration itself. Even when the subproblem is solved inexactly, the same inner iterate yields the value and a limiting Jacobian of the full proximal mapping at a common perturbed argument. Under quadratic growth, the objective values converge globally at a linear rate with a fixed relative tolerance for the proximal subproblems. The local convergence results for regularized least squares require no further tightening of this tolerance.  The same approach may be useful for other composite problems, such as the fused and clustered lasso~\cite{LST18F,LLST19}. 

\emph{Disclosure on AI Use.} The main idea and the algorithmic framework were developed by the author. The mathematical derivations and theoretical proofs were developed through the author's interaction with DeepSeek-V4.1. The author designed the numerical experiments, and AI tools generated the initial MATLAB implementation. The author subsequently tuned the algorithmic parameters and conducted the numerical tests that produced the results reported in this paper. AI tools also assisted with the literature review and manuscript preparation. The author assumes responsibility for all content.

\appendix
\section{Finite termination for polyhedral functions}\label{app:faces}
For the least squares loss in \eqref{ls}, we give a more precise estimate for the number of iterations in Theorem~\ref{local}(i). Let $K$, $T_K$, and $D_K$ be as in the proof of Lemma~\ref{geometry}. If $u\in K+\sigma D_K$ and $Q$ is the orthogonal projector onto $T_K$, we say that $K$ is selected at the current iteration. Let $U$ be a matrix whose columns form an orthonormal basis for $T_K$. Since $D=Q=UU\T$, we have $s=U\alpha$ for an exact solution of \eqref{solve}. Thus \eqref{solve} reduces to
\begin{equation}\label{poly}
 (AU)\T(AU)\alpha=-U\T(\xh-z)/\sigma,\qquad w=z+U\alpha .
\end{equation}
By \eqref{kernel}, $I-V$ is nonsingular exactly when $AU$ has full column rank. For $T_K=\{0\}$ the equation is vacuous and $w=z$.

Consider the polyhedron $\Gamma_K=\{A\T(Ax-b)+\xi:x\in K,\ \xi\in D_K\}$. It follows from \eqref{face} that $0\in\Gamma_K$ if and only if there is an $x_K\in K\cap\Xs$ with $\us\in D_K$. For example, if $A=0$ and $h(x)=|x|$, then $K=[0,\infty)$ contains the solution whereas $\Gamma_K=\{1\}$. Since there are only finitely many sets $\Gamma_K$ and each is closed,
\[
 \delta:=\min_{K:\,0\notin\Gamma_K}\dist(0,\Gamma_K)>0 ,
\]
where the minimum over the empty set is taken to be $+\infty$.

\begin{proposition}\label{finite}
Suppose that $h$ is polyhedral and $\ker A\cap\Ts=\{0\}$. Whenever $I-V_k$ is nonsingular, suppose that the Newton equation is solved exactly and $w_k$ is tested. Then Algorithm~\ref{alg} produces a solution in at most
\[
 1+\left\lfloor\frac{\Phi(x_0)-\Phi(\xs)}
 {(1-\theta-\beta)\underline\sigma\,\delta^2}\right\rfloor
\]
updates. Without the rank condition, if each Newton system is either solved exactly or omitted, any infinite sequence generated by the polyhedral version of Algorithm~\ref{alg} has finite length and converges R-linearly to a minimizer of $\Phi$ in \eqref{ls}.
\end{proposition}
\begin{proof}
For the selected $K$, $z\in K$, $\xi=(u-z)/\sigma\in D_K$, and $(\xh-z)/\sigma=A\T(Az-b)+\xi\in\Gamma_K$. If $0\in\Gamma_K$, then $K\subseteq\K$ and $z-x_K\in T_K$. Since $U\T(\xi-\us)=0$,
\[
 U\T(\xh-z)/\sigma=U\T A\T A(z-x_K).
\]
Thus $x_K$ is the unique Newton iterate whenever $AU$ has full column rank. Under the rank condition this is always the case for $0\in\Gamma_K$, since $T_K\subseteq\Ts$. If $\delta=+\infty$, the first update gives a solution. Otherwise every update that does not produce a solution satisfies $\norm{\xh-z}/\sigma\ge\delta$ and, by \eqref{down}, decreases $\Phi$ by at least $(1-\theta-\beta)\underline\sigma\,\delta^2$. This proves the bound.

For an infinite sequence, \eqref{down} implies that $\norm{\xh_k-z_k}/\sigma_k\to0$. Consequently, for all sufficiently large $k$, $0\in\Gamma_K$ for every selected $K$. An exact Newton step for a nonsingular system would yield an optimal solution. Thus $x_{k+1}=z_k$ eventually. By \eqref{stop} and \eqref{descent},
\[
 \norm{x_{k+1}-x_k}\le(1+\theta)\norm{\xh_k-z_k}
 \le(1+\theta)\left(\frac{\overline\sigma}{1-\theta}
       (\Phi(x_k)-\Phi(\xs))\right)^{1/2}.
\]
The result now follows by summing this inequality and applying Theorem~\ref{global}.
\end{proof}

An explicit constant in \eqref{contract} can also be obtained. Put $v=(\xh-z)/\sigma$. For $0\in\Gamma_K$ let $M_K=U\T A\T AU$. Writing $z-x_K=Uq$ and using $U\T v=M_Kq$ gives
\[
 \Phi(z)-\Phi(\xs)=\tfrac12\norm{A(z-x_K)}^2
 =\tfrac12(U\T v)\T M_K^\dagger(U\T v).
\]
For $0\notin\Gamma_K$, $\norm v\ge\delta$. Hence the bound on $\Phi(x^+)$ in \eqref{boundz} and the contraction \eqref{contract} hold with
\[
 c=\max\left\{\frac{\Phi(x_0)-\Phi(\xs)}{\delta^2},
          \tfrac12\max_{K:\,0\in\Gamma_K}\norm{M_K^\dagger}\right\},
\]
with zero contribution for an empty matrix or an infinite denominator.

\begin{example}\label{ex:rank}
The uniqueness of the solution alone does not guarantee finite termination. Let $a,\lambda>0$, $0<\gamma<1$, and
\[
 A=\begin{pmatrix}1&\gamma&\gamma\\0&1&1\end{pmatrix},
 \qquad b=\begin{pmatrix}a+\lambda\\\lambda(1-\gamma)\end{pmatrix},
 \qquad h(x)=\lambda\norm x_1 .
\]
For $\xs=(a,0,0)\T$ we have $\us=\lambda(1,1,1)\T$, so $\xs$ is optimal and $\mathcal E_1=\{1,2,3\}$. Every solution is nonnegative and satisfies $Ax=(a,0)\T$. Thus the last two components must be zero and the solution is unique.

Let $x_0=0$ and solve \eqref{eqprox} exactly. By symmetry, write $x_k=(a-\rho_k,t_k,t_k)\T$ and set $e_k=(\rho_k,\sqrt2\,t_k)\T$. On the nonnegative orthant the objective difference is $[(-\rho+2\gamma t)^2+4t^2]/2$. Since this change of variables preserves distances on the subspace $(x)_2=(x)_3$, the proximal iteration is given by
\[
 e_{k+1}=(I+\sigma_k B)^{-1}e_k,\qquad
 B=\begin{pmatrix}1&-\sqrt2\gamma\\-\sqrt2\gamma&2(1+\gamma^2)\end{pmatrix},
 \qquad e_0=(a,0)\T .
\]
Indeed, all entries of the inverse are positive and its spectral norm is less than one. Thus $0<\rho_{k+1}<a$ and $t_{k+1}>0$, as required. All three components of the proximal point are strictly positive. Consequently $Q=I$ and $H=\sigma_k A\T A$ is singular at every iteration. By \eqref{kernel}, $I-V$ is also singular. Hence Algorithm~\ref{alg} takes only proximal steps and never terminates.
\end{example}

\phantomsection
\bibliographystyle{siamplain}
\raggedbottom
\interlinepenalty=10000\relax
\bibliography{sources}
\end{document}